\documentclass[11pt,a4paper]{article}

\usepackage{graphicx,latexsym,euscript,makeidx,color,bm}
\usepackage{amsmath,amsfonts,amssymb,amsthm,thmtools,mathtools,mathrsfs,enumerate}
\usepackage[colorlinks,linkcolor=blue,anchorcolor=green,citecolor=red,hypertexnames=false]{hyperref}

\usepackage{tikz}
\usetikzlibrary{fit,calc,positioning}
\tikzstyle{Block}=[rectangle,minimum width=3cm,minimum height=1cm,text centered,text width=5.2cm,draw=black]
\tikzstyle{Implication}=[rectangle,minimum width=3cm,minimum height=1cm,text centered,text width=5.2cm]
\tikzstyle{jian}=[<->, >=stealth]

\usepackage{geometry}
\allowdisplaybreaks[4]

  \def\cA{{\cal A}} \def\BA{{\bm A}}  \def\bA{\bar{A}} \def\hA{\widehat{A}} \def\tA{\widetilde{A}}
\def\dbB{\mathbb{B}}     \def\bB{\bar{B}} \def\hB{\widehat{B}} 
\def\dbC{\mathbb{C}}     \def\bC{\bar{C}} \def\hC{\widehat{C}} \def\tC{\widetilde{C}}
\def\dbD{\mathbb{D}}  \def\cD{{\cal D}}   \def\hD{\widehat{D}} \def\bD{\bar D}
\def\dbE{\mathbb{E}} \def\sE{\mathscr{E}}   
\def\dbF{\mathbb{F}} \def\sF{\mathscr{F}}

  \def\cI{{\cal I}}

  \def\cL{{\cal L}}  
     
\def\dbN{\mathbb{N}}    
    
\def\dbP{\mathbb{P}}    
    
\def\dbR{\mathbb{R}}  \def\cR{{\cal R}}  
\def\dbS{\mathbb{S}} \def\sS{\mathscr{S}} \def\cS{{\cal S}}  
    
  \def\cU{{\cal U}}

  \def\cX{{\cal X}}  
  \def\cY{{\cal Y}} \def\BY{{\bm Y}}    
  \def\cZ{{\cal Z}}   

\def\hb{\hbox}
\def\ms{\medskip}

        \def\lan{\langle}    
   \def\ran{\rangle}    \def\tr{\hb{tr$\,$}}
         \def\rank{\hb{rank\,}}
\def\no{\noindent}

     \def\({\Big (}       \def\ba{\begin{aligned}}
      \def\){\Big )}       \def\ea{\end{aligned}}
\def\ges{\geqslant}      \def\[{\Big[}        \def\bel{\begin{equation}\label}
          \def\]{\Big]}        \def\ee{\end{equation}}
      \def\q{\quad}        
         \def\qq{\qquad}      

  \def\G{\Gamma}      \def\Om{\Omega}

\def\bp{\begin{pmatrix}}
\def\ep{\end{pmatrix}}

                 \def\hb{\hbox}
\def\ms{\medskip}              
          \def\lan{\langle}       
\def\q{\quad}         \def\ran{\rangle}       \def\tr{\hb{tr$\,$}}
\def\qq{\qquad}             
\def\no{\noindent}

  \def\({\Big(}           
       \def\){\Big)}           \def\ges{\geqslant}
   \def\[{\Big[}           
\def\wh{\widehat}     \def\]{\Big]}

\DeclareMathOperator{\im}{im}
\DeclareMathOperator{\diag}{diag}

\DeclareMathOperator{\Span}{span}

\newtheoremstyle{thry}
{}      
{}      
{\sl}   
{}      
{\bf}   
{.}     
{.5em}  
{}      

\theoremstyle{thry}

\newtheorem{theorem}{Theorem}[section]
\newtheorem{proposition}[theorem]{Proposition}

\newtheorem{lemma}[theorem]{Lemma}

\theoremstyle{definition}
\newtheorem{definition}[theorem]{Definition}
\newtheorem{example}[theorem]{Example}

\theoremstyle{remark}
\newtheorem{remark}[theorem]{Remark}

\makeatletter
   
   \@addtoreset{equation}{section}
   \newcommand{\setword}[2]{%
   \phantomsection
   #1\def\@currentlabel{\unexpanded{#1}}\label{#2}%
   }
\makeatother

\begin{document}

\title{\bf Stabilizability for Mean-Field Stochastic Linear Systems}

\author{
Jingrui Sun\thanks{
Department of Mathematics and SUSTech International Center for Mathematics, Southern University of Science and Technology, Shenzhen, Guangdong 518055, China (Email: sunjr@sustech.edu.cn).
The author is supported by the National Natural Science Foundation of China (Grant No. 12671536) and the Shenzhen Science and Technology Program (Grant No. JCYJ20250604144337051).
}
~~~
Lvning Yuan\thanks{
School of Mathematics and Computing Science,
Guangxi Colleges and Universities Key Laboratory of Data Analysis and
Computation, Guilin University of Electronic Technology, Guilin, 541004,
China (Email: yuanln@guet.edu.cn).
This author is supported by the Tianyuan Fund for Mathematics of NSFC (Grant No. 12626733).
}
~~~
Xurun Zuo\thanks{Corresponding author. Department of Mathematics, Southern University of Science and Technology, 
Shenzhen, 518055, China (Email: 12331006@mail.sustech.edu.cn).}
}

\maketitle

\no{\bf Abstract.}
This paper characterizes the stability and stabilizability of linear mean-field stochastic differential equations and shows how the criteria depend on the initial time. 
At positive initial times, the uncontrolled system is stable if and only if both the deterministic mean system and the associated non-mean-field system are stable.
At time zero, the latter need only be stable from initial states in a subspace determined by the diffusion coefficients.
For the homogeneous controlled system, open-loop and closed-loop stabilizability coincide at every initial time. 
For nonhomogeneous systems, we determine when all admissible controls admit a common feedback representation.
We further derive spectral criteria for stabilizability in terms of the maximal stabilizable subspace of the associated non-mean-field system. 
Under a full row rank condition on the control coefficients in the diffusion term, we reduce the system to a backward-structured form and obtain Hautus-type criteria for stabilizability.

\ms

\no{\bf Key words.}
Mean-field SDEs, stability, stabilizability, algebraic Riccati equation, backward-structured systems, Hautus-type criteria.

\ms
\no{\bf MSC codes.}
93D15, 60H10, 93E03, 93E15.

\section{Introduction}
\label{Sec:Intro}

Let $(\Om,\sF,\dbP)$ be a complete probability space on which a standard one-dimensional Brownian motion $W=\{W(t);t\ges0\}$ is defined, and let $\dbF=\{\sF_t\}_{t\ges0}$ be the usual augmentation of the natural filtration generated by $W$.
For $t\geq0$, denote by $L_{\sF_t}^2(\Omega;\dbR^n)$ the space of $\sF_t$-measurable, square-integrable $\dbR^n$-valued random variables, and by $L_{\dbF}^2(t,\infty;\dbR^m)$ the space of $\dbF$-progressively measurable, square-integrable $\dbR^m$-valued processes on $[t,\infty)$.
Consider the following controlled system
\begin{equation}
\label{eq:system}
    \begin{cases}
        dX(s)=[AX(s)+\bar A\dbE X(s)+Bu(s)+\bar B\dbE u(s)]ds\\
        \qquad\qquad+[CX(s)+\bC\dbE X(s)+Du(s)+\bD\dbE u(s)]dW(s),\quad s\geq t,\\
        X(t)=\eta,
    \end{cases}
\end{equation}
where the coefficients
\begin{align*}
    A,\bA,C,\bar C\in\dbR^{n\times n},\quad B,\bar B,D,\bD\in\dbR^{n\times m}
\end{align*}
are constant matrices.
We say that system \eqref{eq:system} is {\it $L^2$-stabilizable at $t$} if there exists a pair $\Theta=(\Theta_1,\Theta_2)\in\dbR^{m\times n}\times\dbR^{m\times n}$ such that the solution $X_{\Theta}(\cdot)$ of {\it the closed-loop system} 
\begin{align}
\label{eq:closed-loop-system}
    \begin{cases}
        dX_{\Theta}(s)=[A_{\Theta_2}X_{\Theta}(s)+(\hA_{\Theta_1}-A_{\Theta_2})\dbE X_{\Theta}(s)]ds\\
        \qquad\qquad\quad+[C_{\Theta_2}X_{\Theta}(s)+(\hC_{\Theta_1}-C_{\Theta_2})\dbE X_{\Theta}(s)]dW(s),\quad s\geq t,\\
        X_{\Theta}(t)=\eta
    \end{cases}
\end{align}
belongs to $L_{\dbF}^2(t,\infty;\dbR^n)$ for any $\eta\in L_{\sF_t}^2(\Omega;\dbR^n)$, where
\begin{align*}
    &\hA_{\Theta_1}=\hA+\hB\Theta_1,\quad A_{\Theta_2}=A+B\Theta_2,\quad\hC_{\Theta_1}=\hC+\hD\Theta_1,\quad C_{\Theta_2}=C+D\Theta_2,\\
    &\hA=A+\bA,\quad\hB=B+\bB,\quad\hC=C+\bC,\quad\hD=D+\bD.
\end{align*}

\ms

Stabilizability of stochastic linear systems has long been studied in the literature.
Early work by Wonham \cite{wonham1967,wonham1968} investigated the optimal control and stabilizability of stochastic linear systems using Riccati equations.
Willems and Willems \cite{willems1976} subsequently established Riccati criteria for the mean-square feedback stabilizability of stochastic linear systems.
Ait Rami and Zhou \cite{rami2000} related stabilizability of stochastic linear systems to stochastic algebraic Riccati equations and linear matrix inequalities.
Zhang and Chen \cite{zhang2004} studied stabilizability by means of the spectra of generalized Lyapunov operators.
Damm \cite{damm2007} used positive-operator theory to characterize the relationship between detectability of stochastic linear systems and stabilizability of their dual systems.
Zhang, Zhang, and Chen \cite{zhang2008} further developed generalized Lyapunov methods for stochastic stabilization and exact detectability.
Sun and Yong \cite{sun-yong2018,Sun-Yong2020} proved that open-loop $L^2$-stabilizability and closed-loop $L^2$-stabilizability are equivalent, and that both are equivalent to the existence of a positive definite solution to an associated algebraic Riccati equation.
Recently, Sun \cite{sun2026} established a Hautus-type criterion for stabilizability of backward-structured stochastic linear systems.

\ms

For mean-field systems, Huang, Li, and Yong \cite{huang2015} studied stability, stabilizability, and infinite-horizon linear-quadratic control for systems with constant coefficients, and investigated the algebraic Riccati equations through semidefinite programming.
Qi, Zhang, and Wu \cite{qi2019} characterized stabilizability in terms of coupled algebraic Riccati equations under exact detectability or exact observability assumptions.
Li, Shi, and Yong \cite{li-shi-yong2021} studied infinite-horizon mean-field linear-quadratic games and also treated the associated optimal control problem through algebraic Riccati equations.
Mei, Wei, and Yong \cite{mei2025} studied the $L^2$-stabilizability of mean-field stochastic linear systems with regime switching.

\ms

However, these studies do not explicitly address the distinction between deterministic and random initial states in the analysis of stability and stabilizability.
Recently, Sun, Yuan and Zuo \cite{sun-yuan-zuo2026} revealed an initial-time dichotomy for the controllability of backward-structured mean-field SDEs.
Motivated by this result, we investigate stability and stabilizability separately at zero and positive initial times, corresponding to the deterministic and random initial states, respectively.
The main results of this paper are summarized as follows.

\ms

(i)
We first show in \autoref{thm:stability-equivalence} that the four notions of stability for system \eqref{eq:A-barA-C-barC} are equivalent at each fixed initial time. 
\autoref{thm:stability-operator} and \autoref{thm:stable-t=0} characterize $L^2$-stability at positive initial times and zero initial time, respectively.
These characterizations show that $L^2$-stability of mean-field system \eqref{eq:A-barA-C-barC} has different properties at positive initial times and zero initial time.
For non-mean-field systems, $L^2$-stability is independent of the initial time, as \autoref{prop:SDE-stable} shows.
For the corresponding uncontrolled nonhomogeneous mean-field system, \autoref{thm:stable-nonhomogeneous} gives necessary and sufficient conditions for the solution to be square-integrable on the infinite horizon.

\ms

(ii)
We next characterize the $L^2$-stabilizability of system \eqref{eq:system} at positive initial times in \autoref{thm:stabilizability-Riccati} and zero initial time in \autoref{thm:stabilizable-t=0}.
These results establish the equivalence of open-loop and closed-loop $L^2$-stabilizability at every initial time.
At positive initial times, \autoref{thm:stabilizable-two-system} identifies the set of stabilizers as the Cartesian product of the stabilizer sets for the deterministic mean system and the associated non-mean-field stochastic system.
For the nonhomogeneous system \eqref{eq:MF-SDE-nonhomogeneous}, \autoref{thm:stabilizable-nonhomogeneous} gives sufficient conditions for the existence of admissible controls for all square-integrable initial states and characterizes when all admissible controls admit a common feedback representation.

\ms

(iii) 
Finally, we derive spectral criteria for the $L^2$-stabilizability of system \eqref{eq:system} in \autoref{thm:spectral-criteria}.
When $D$ and $\hD$ both have full row rank, \autoref{thm:full-rank} reduces system \eqref{eq:system} to a backward-structured system of the form \eqref{eq:backward-system} while preserving $L^2$-stabilizability at every initial time.
For backward-structured system \eqref{eq:backward-system}, \autoref{thm:Hautus} establishes Hautus-type criteria for $L^2$-stabilizability at any initial time.

\ms

The rest of the paper is organized as follows.
\autoref{sec:preliminaries} introduces the notation and defines stability and stabilizability.
\autoref{sec:stability} characterizes the $L^2$-stability of system \eqref{eq:A-barA-C-barC}.
\autoref{sec:stabilizability} characterizes the $L^2$-stabilizability of system \eqref{eq:system} and derives spectral criteria at positive initial times and zero initial time.

\section{Preliminaries}
\label{sec:preliminaries}

In this section, we introduce the notation used throughout this paper and define the notions of stability and stabilizability.

\ms

In this paper, $\dbR^{n\times m}$ denotes the space of real $n\times m$ matrices equipped with the Frobenius inner product $\lan\cdot,\cdot\ran$:
$$\lan M,N\ran\triangleq\tr(M^{\top}N),\quad M,N\in\dbR^{n\times m}.$$
The norm of $M\in\dbR^{n\times m}$ induced by $\lan\cdot,\cdot\ran$ is denoted by $|M|$. 
For a matrix $M\in\dbR^{n\times m}$, we denote its transpose, Moore-Penrose inverse, range, and kernel by $M^{\top}$, $M^{\dagger}$, $\im M$, and $\ker M$, respectively.
For $M\in\dbR^{n\times n}$, we denote its trace by $\tr(M)$.
Let $\dbS^n\subset\dbR^{n\times n}$ denote the subspace of symmetric matrices.
We write $\dbS_+^n$ for the subset of positive definite matrices in $\dbS^n$, and $\bar\dbS_+^n$ for the subset of positive semi-definite matrices in $\dbS^n$.
For $M\in\dbS^n$, let $\lambda_{\min}(M)$ and $\lambda_{\max}(M)$ denote its smallest and largest eigenvalues, respectively.
The identity matrix in $\dbR^{n\times n}$ is denoted by $I_n$, or simply by $I$ when no confusion can arise.
For a linear subspace $\cA\subset\dbR^n$, denote by $\cA^{\perp}$ the orthogonal complement of $\cA$.
Denote by $\dbC$ the set of complex numbers and by $\Re z$ the real part of the complex number $z$.
Denote $\bar\dbC_+=\{z\in\dbC:\Re z\geq0\}$ and $\dbC_-=\{z\in\dbC:\Re z<0\}$.
For a linear operator or a square matrix $\cL$, we denote its spectrum by $\sigma(\cL)$.
Denote by $\dbN$ the set $\{0,1,2,\cdots\}$ and by $\dbN_+$ the set $\{1,2,\cdots\}$.

\ms

For a random vector $\xi$, we write $\xi\in\sF_t$ if $\xi$ is $\sF_t$-measurable.
For a stochastic process $X$, we write $X\in\dbF$ if it is progressively measurable with respect to $\dbF$.
For any $0\leq t<T<\infty$, we introduce the following notation:
\begin{align*}
    &L^2_{\sF_t}(\Omega;\dbR^n)\triangleq\{\xi:\Omega\to\dbR^n|\xi\in\sF_t\text{ and }\dbE|\xi|^2<\infty\};\\
    &L_{\dbF}^2(t,T;\dbR^m)\triangleq\left\{u:[t,T]\times\Omega\to\dbR^m|u\in\dbF\text{ and }\dbE\int_t^T|u(s)|^2ds<\infty\right\};\\
    &L_{\dbF}^2(t,\infty;\dbR^m)\triangleq\left\{u:[t,\infty)\times\Omega\to\dbR^m|u\in\dbF\text{ and }\dbE\int_t^{\infty}|u(s)|^2ds<\infty\right\};\\
    &L_{\dbF}^2(\Omega;C([t,T];\dbR^n))\triangleq\Big\{X:[t,T]\times\Omega\to\dbR^n|X\in\dbF,\ X(\cdot)\text{ is continuous} \\
    &\qquad\qquad\qquad\qquad\qquad\qquad\text{and }\dbE\sup_{t\leq s\leq T}|X(s)|^2<\infty\Big\};\\
    &\cX_{loc}[t,\infty)=\bigcap_{T>t}L_{\dbF}^2(\Omega;C([t,T];\dbR^n));\\
    &\cX[t,\infty)=\left\{X(\cdot)\in\cX_{loc}[t,\infty)|\dbE\int_t^{\infty}|X(s)|^2ds<\infty\right\}.
\end{align*}

\ms

Fix $0\leq t<T<\infty$.
For any $\eta\in L_{\sF_t}^2(\Omega;\dbR^n)$, $b,\sigma\in L_{\dbF}^2(t,T;\dbR^n)$ and $u\in L_{\dbF}^2(t,T;\dbR^m)$, \cite[Proposition 2.2]{wei2019} shows that the nonhomogeneous system  
\begin{align}
\label{eq:MF-SDE-nonhomogeneous}
        \begin{cases}
            dX(s)=[AX(s)+\bA\dbE X(s)+Bu(s)+\bB\dbE u(s)+b(s)]ds\\
            \qq\qq+[CX(s)+\bC\dbE X(s)+Du(s)+\bD\dbE u(s)+\sigma(s)]dW(s)\\
            X(t)=\eta
        \end{cases}
\end{align}
admits a unique solution in $L_{\dbF}^2(\Omega;C([t,T];\dbR^n))$.
This result applies to every forward linear mean-field system considered below.
We now introduce the notions of stability.
Consider the uncontrolled system
\begin{equation}
    \label{eq:A-barA-C-barC}
    \begin{cases}
        dX(s)=[AX(s)+\bar A\dbE X(s)]ds+[CX(s)+\bar C\dbE X(s)]dW(s),\quad s>t,\\
        X(t)=\eta.
    \end{cases}
\end{equation}
We denote system \eqref{eq:A-barA-C-barC} by $[A,\bA,C,\bC]$ and the solution of \eqref{eq:A-barA-C-barC} by $X(\cdot;t,\eta)$.
When $t=0$, we denote $X(\cdot;0,x)$ by $X(\cdot;x)$ for any $x\in\dbR^n$.

\begin{definition}
\label{def:stable}
\begin{enumerate}[(i)]
    \item System $[A,\bar A,C,\bar C]$ is said to be {\it $L^2$-stable at $t$} if its solution $X(\cdot;t,\eta)\in\cX[t,\infty)$ for any $\eta\in L_{\sF_t}^2(\Omega;\dbR^n)$.
    \item System $[A,\bar A,C,\bar C]$ is said to be {\it $L^2$-asymptotically stable at $t$} if 
    $$\lim_{s\to\infty}\dbE|X(s;t,\eta)|^2=0,\quad \forall \eta\in L_{\sF_t}^2(\Omega;\dbR^n).$$
    \item System $[A,\bar A,C,\bar C]$ is said to be {\it strongly $L^2$-exponentially stable at $t$} if there exist constants $K,\lambda>0$ such that 
 $$\dbE|X(s;t,\eta)|^2\leq Ke^{-\lambda(s-t)}\dbE|\eta|^2,\quad\forall s\geq t,\quad\forall\eta\in L_{\sF_t}^2(\Omega;\dbR^n).$$
 \item System $[A,\bar A,C,\bar C]$ is said to be {\it $L^2$-exponentially stable at $t$} if for any $\eta\in L_{\sF_t}^2(\Omega;\dbR^n)$, there exist $K,\lambda>0$ such that 
    $$\dbE|X(s;t,\eta)|^2\leq Ke^{-\lambda(s-t)}\dbE|\eta|^2,\quad\forall s\geq t.$$
\end{enumerate}    
\end{definition}

Some implications among related notions of stability were established in \cite[Proposition 3.3]{huang2015}. 
We now prove that the four notions in \autoref{def:stable} are equivalent. 
Set 
\begin{align*}
    \hA=A+\bA,\quad \hC=C+\bC,\quad
    \tA=
    \begin{pmatrix}
        \hA&0\\0&A
    \end{pmatrix},\quad
    \tC=
    \begin{pmatrix}
        0&0\\\hC&C
    \end{pmatrix}.
\end{align*}

\begin{theorem}
\label{thm:stability-equivalence}
    Let $0\leq t<\infty$.
    The following statements are equivalent.
    \begin{enumerate}[(i)]
        \item System $[A,\bA,C,\bC]$ is $L^2$-stable at $t$.
        \item System $[A,\bA,C,\bC]$ is $L^2$-asymptotically stable at $t$.
        \item System $[A,\bA,C,\bC]$ is strongly $L^2$-exponentially stable at $t$.
        \item System $[A,\bA,C,\bC]$ is $L^2$-exponentially stable at $t$.
    \end{enumerate}
    Therefore, we refer to these four types of stability collectively as $L^2$-stability.
\end{theorem}

\begin{proof}
Fix any $\eta\in L_{\sF_t}^2(\Omega;\dbR^n)$.
Let $X(\cdot)\equiv X(\cdot;t,\eta)$ be the solution of system $[A,\bA,C,\bC]$ and 
$$\BY(\cdot)\triangleq\diag([\dbE X(\cdot)][\dbE X(\cdot)]^{\top},\dbE[(X(\cdot)-\dbE X(\cdot))(X(\cdot)-\dbE X(\cdot))^{\top}]).$$
Then $\BY(\cdot)$ satisfies the following matrix-valued ODE
\begin{equation}
\label{eq:MF-SDE-expectation-bolck}
    \begin{cases}
        d\BY(s)=[\tA\BY(s)+\BY(s)\tA^{\top}+\tC\BY(s)\tC^{\top}]ds,\quad s\geq t,\\
        \BY(t)=
        \begin{pmatrix}
            \dbE\eta(\dbE\eta)^{\top}&0\\
            0&\dbE[(\eta-\dbE\eta)(\eta-\dbE \eta)^{\top}]
        \end{pmatrix}.
    \end{cases}
\end{equation}

(i) $\implies$ (ii).
By It\^o's formula and (i), we obtain  
\begin{align*}
    &\dbE|X(s)|^2-\dbE|\eta|^2\\
    =&\int_t^s\{\dbE[X^{\top}(A+A^{\top}+C^{\top}C)X]+(\dbE X^{\top})(\bA+\bA^{\top}+C^{\top}\bC+\bC^{\top}C+\bC^{\top}\bC)(\dbE X)\}dr\\
    \leq&K\int_t^s\dbE|X(r)|^2dr\leq K\dbE\int_t^{\infty}|X(s)|^2ds<\infty,\quad\forall s>t.
\end{align*}
Then the function $s\mapsto\dbE|X(s)|^2$ is bounded uniformly on $[t,\infty)$ and
\begin{align*}
    |\dbE|X(s)|^2-\dbE|X(r)|^2|
    \leq\int_s^rK\dbE|X(\tau;t,\eta)|^2d\tau
    \leq K|r-s|,\quad\forall t\leq s\leq r.
\end{align*}
Hence, $s\mapsto\dbE|X(s)|^2$ is uniformly continuous and integrable on $[t,\infty)$, which implies that  $\lim_{s\to\infty}\dbE|X(s;t,\eta)|^2=0$.
This proves (ii).

(ii) $\implies$ (iii).
Since
\begin{align*}
    0\leq|\BY(s)|\leq\tr\BY(s)=\dbE|X(s)|^2,\quad\forall s\geq t,
\end{align*}
it follows by (ii) that $\lim_{s\to\infty}|\BY(s)|=0$.
After vectorization, \eqref{eq:MF-SDE-expectation-bolck} becomes a finite-dimensional linear ordinary differential equation.
By \cite[Lemma 2.2]{zuo2026}, there exist constants $K,\lambda>0$, which are independent of the initial state $\eta$, such that
\begin{align*}
    |\BY(s)|\leq Ke^{-\lambda(s-t)}|\BY(t)|,\quad\forall s\geq t.
\end{align*}
Hence, we obtain
\begin{align*}
    \dbE|X(s)|^2=\tr\BY(s)\leq\sqrt{2n}|\BY(s)|\leq\sqrt{2n}Ke^{-\lambda(s-t)}|\BY(t)|\leq\sqrt{2n}Ke^{-\lambda(s-t)}\dbE|\eta|^2,\quad\forall s\geq t.
\end{align*}

(iii) $\implies$ (iv) $\implies$ (i) is obvious.
This completes the proof.
\end{proof}

The following proposition gives a necessary condition for $L^2$-stability.

\begin{proposition}
\label{prop:hA}
    Suppose that system $[A,\bA,C,\bC]$ is $L^2$-stable at $t\geq0$.
    Then $\sigma(\hA)\subset\dbC_-$.
\end{proposition}

\begin{proof}
    Since 
    \begin{align*}
        |e^{(s-t)\hA}x|=|\dbE X(s;t,x)|\leq[\dbE|X(s;t,x)|^2]^{\frac{1}{2}},\quad\forall s\geq t,\quad\forall x\in\dbR^n,
    \end{align*}
   we obtain $\lim_{s\to\infty}|e^{(s-t)\hA}x|=0$ for any $x\in\dbR^n$ by \autoref{thm:stability-equivalence}.
   This proves that $\sigma(\hA)\subset\dbC_-$.
\end{proof}

The following result gives a characterization of $\sigma(A)\subset\dbC_-$; see \cite{boyd1994linear}.

\begin{lemma}
\label{lem:A}
    Suppose that $A\in\dbR^{n\times n}$.
    The following statements are equivalent.
    \begin{enumerate}[(i)]
        \item $\sigma(A)\subset\dbC_-$.
        \item There exists $P\in\dbS_+^n$ such that $AP+PA^{\top}<0$.
        \item For any $Q\in\dbS_+^n$, there exists a unique $P\in\dbS_+^n$ such that $AP+PA^{\top}+Q=0$.
    \end{enumerate}
\end{lemma}

Next, we introduce several notions related to stabilizability.
Denote system \eqref{eq:system} by $[A,\bA,C,\bC;B,\bB,D,\bD]$ and its solution by $X(\cdot;t,\eta,u)$.

\begin{definition}
\label{def:stabilizable}
    \begin{enumerate}[(i)]
        \item 
    System $[A,\bar A,C,\bar C;B,\bar B,D,\bar D]$ is {\it (closed-loop) $L^2$-stabilizable at $t$} if there exist matrices $\Theta_1,\Theta_2\in\dbR^{m\times n}$ such that system $[A+B\Theta_2,\bar A+\hB\Theta_1-B\Theta_2,C+D\Theta_2,\bar C+\hD\Theta_1-D\Theta_2]$ is $L^2$-stable at $t$.
    In this case, $(\Theta_1,\Theta_2)$ is called a {\it stabilizer} of $[A,\bar A,C,\bar C;B,\bar B,D,\bar D]$ at $t$.
    The set of all stabilizers of $[A,\bar A,C,\bar C;B,\bar B,D,\bar D]$ at $t$ is denoted by $\sS_t\equiv\sS_t[A,\bar A,C,\bar C;B,\bar B,D,\bar D]$.
    \item 
    A control $u(\cdot)\in L_{\dbF}^2(t,\infty;\dbR^m)$ is {\it admissible with respect to $(t,\eta)$} if $X(\cdot;t,\eta,u)\in\cX[t,\infty)$.
    The set of all admissible controls of system $[A,\bar A,C,\bar C;B,\bar B,D,\bar D]$ with initial pair $(t,\eta)$ is denoted by $\cU(t,\eta)$.
    System $[A,\bA,C,\bC;B,\bB,D,\bD]$ is said to be {\it open-loop $L^2$-stabilizable at $t$} if 
    \begin{align*}
        \cU(t,\eta)\neq\emptyset,\quad\forall\eta\in L_{\sF_t}^2(\Omega;\dbR^n).
    \end{align*}
    \end{enumerate}
\end{definition}

To facilitate the stability analysis in the sequel, we conclude this section with a lemma concerning the Lyapunov operator $\cL_{(A,C)}:\dbS^n\to\dbS^n$, defined by 
\begin{align*}
    \cL_{(A,C)}(H)=AH+HA^{\top}+CHC^{\top},\quad H\in\dbS^n.
\end{align*}

\begin{lemma}
\label{lem:representation-Lyapunov-equation}
    Let $0\leq t<T<\infty$.
    Suppose that $Q(\cdot)\in C([t,T];\dbS^n)$ and $Y(\cdot)$ satisfies the $\dbS^n$-valued linear ODE
    \begin{equation}
    \label{eq:Lyapunov-nonhomogeneous}
    \begin{cases}
         dY(s)=[\cL_{(A,C)}(Y(s))+Q(s)]ds,\quad s\in[t,T],\\
         Y(t)=M\in\dbS^n.
    \end{cases}
    \end{equation} 
    Then the following statements hold.
    \begin{enumerate}[(i)]
        \item $Y(\cdot)$ admits the representation
        \begin{align}
        Y(s)&=e^{(s-t)\cL_{(A,C)}}(M)+\int_t^se^{(s-r)\cL_{(A,C)}}(Q(r))dr,\quad s\in[t,T],\label{eq:representation-Lyapunov-operator}\\
        &=\dbE[\Psi(s)M\Psi(s)^{\top}]+\dbE\int_t^s\Psi(s)\Psi(r)^{-1}Q(r)[\Psi(r)^{-1}]^{\top}\Psi(s)^{\top}dr,\quad s\in[t,T],\label{eq:representation-Lyapunov}
        \end{align}
        where $\Psi(\cdot)=\{\Psi(s);t\leq s<\infty\}$ is the solution of the matrix-valued linear SDE
        \begin{equation}
        \label{eq:fundamental-matrix}
        \begin{cases}
        d\Psi(s)=A\Psi(s)ds+C\Psi(s)dW(s),\quad s\geq t,\\
        \Psi(t)=I.
        \end{cases}
        \end{equation}
        \item  
         $e^{s\cL_{(A,C)}}(H)\in\dbS_+^n$ (respectively, $\bar\dbS_+^n$) for any $H\in\dbS_+^n$ (respectively, $\bar\dbS_+^n$) and $s\geq0$.
        Consequently, if $M>0$ (respectively, $\geq0$) and $Q(s)>0$ (respectively, $\geq0$) for all $s\in[t,T]$, then $Y(s)\in\dbS_+^n$ (respectively, $\bar\dbS_+^n$) for all $s\in[t,T]$.
    \end{enumerate}
\end{lemma}

\begin{proof}
    (i)
    \eqref{eq:representation-Lyapunov-operator} follows directly from the variation-of-constants formula.
    It remains to show \eqref{eq:representation-Lyapunov}.
    Applying It\^o's formula to $Y_1(\cdot)\triangleq\Psi(\cdot)\int_t^{\cdot}\Psi(r)^{-1}Q(r)[\Psi(r)^{-1}]^{\top}dr\Psi(\cdot)^{\top}$ and $Y_2(\cdot)\triangleq\Psi(\cdot)M\Psi(\cdot)^{\top}$, we obtain
\begin{align*}
    \begin{cases}
        dY_1(s)=[AY_1(s)+Y_1(s)A^{\top}+CY_1(s)C^{\top}+Q(s)]ds+[CY_1(s)+Y_1(s)C^{\top}]dW,\\
    dY_2(s)=[AY_2(s)+Y_2(s)A^{\top}+CY_2(s)C^{\top}]ds+[CY_2(s)+Y_2(s)C^{\top}]dW,
    \end{cases}
\end{align*}
which implies that $\dbE Y_1(\cdot)$ and $\dbE Y_2(\cdot)$ satisfy the ODEs
\begin{equation*}
    \begin{cases}
        \frac{d}{ds}\dbE Y_1(s)=A\dbE Y_1(s)+\dbE Y_1(s)A^{\top}+C\dbE Y_1(s)C^{\top}+Q(s),\quad\dbE Y_1(t)=0,\\
        \frac{d}{ds}\dbE Y_2(s)=A\dbE Y_2(s)+\dbE Y_2(s)A^{\top}+C\dbE Y_2(s)C^{\top},\quad \dbE Y_2(t)=M.
    \end{cases}
\end{equation*}
Therefore, $\dbE Y_1(\cdot)+\dbE Y_2(\cdot)$ satisfies \eqref{eq:Lyapunov-nonhomogeneous}, and hence \eqref{eq:representation-Lyapunov} holds by the uniqueness of the solution.

(ii)
Combining \eqref{eq:representation-Lyapunov} and \eqref{eq:representation-Lyapunov-operator}, we obtain 
        \begin{align*}
            e^{(s-t)\cL_{(A,C)}(M)}=\dbE[\Psi(s)M\Psi(s)^{\top}],\quad\forall s\geq t,
        \end{align*}
        by setting $Q(\cdot)\equiv0$, where $\Psi(\cdot)$ satisfies \eqref{eq:fundamental-matrix}.
        This proves that the semigroup $e^{s\cL_{(A,C)}}$ preserves both positive definiteness and positive semidefiniteness.
        The assertion concerning $Y(\cdot)$ follows from \eqref{eq:representation-Lyapunov-operator}.
        This completes the proof.
\end{proof}

\section{Stability}
\label{sec:stability}

In this section, we investigate equivalent characterizations of $L^2$-stability of system $[A,\bA,C,\bC]$.
By the proof of \autoref{thm:stability-equivalence}, $L^2$-stability of system $[A,\bA,C,\bC]$ at $t$ is equivalent to the condition that, for any $\eta\in L_{\sF_t}^2(\Omega;\dbR^n)$, the solution $\BY(\cdot)$ of \eqref{eq:MF-SDE-expectation-bolck} satisfies $\lim_{s\to\infty}|\BY(s)|=0$ .
When $t=0$, the lower-right block of the initial matrix $\BY(t)$ is zero, whereas it may be nonzero when $t>0$. 
This distinction requires a separate analysis of the two cases $t=0$ and $t>0$.

\subsection{Stability at positive initial times}

We first consider the case $t>0$.
Since the solution $\BY(\cdot)$ of \eqref{eq:MF-SDE-expectation-bolck} is block diagonal, it is convenient to introduce the following sets:
\begin{align*}
    \begin{cases}
        \bar\cS_+^{2n}:=\{\diag(M_1,M_2):M_1,M_2\in\bar\dbS_+^n\},\\
        \cS_+^{2n}:=\{\diag(M_1,M_2):M_1,M_2\in\dbS_+^n\},\\
        \cS^{2n}:=\{\diag(M_1,M_2):M_1,M_2\in\dbS^n\}.
    \end{cases}
\end{align*}
The following lemma shows that the initial matrices in \eqref{eq:MF-SDE-expectation-bolck} span the space of block diagonal symmetric matrices.

\begin{lemma}
\label{lem:cS2n}
    Let $t>0$ and  
    \begin{align}
    \label{set:cI}
        \cI_t\triangleq
    \left\{S(\eta):=
    \begin{pmatrix}
            \dbE\eta(\dbE\eta)^{\top}&0\\
            0&\dbE[(\eta-\dbE\eta)(\eta-\dbE \eta)^{\top}]
    \end{pmatrix}:
        \eta\in L_{\sF_t}^2(\Omega;\dbR^n)
    \right\}.
    \end{align}
    Then $\Span\cI_t=\cS^{2n}$.
\end{lemma}

\begin{proof}
    Since $\cI_t\subset\cS^{2n}$, it follows that $\Span\cI_t\subset\cS^{2n}$.
    It remains to show that $\cS^{2n}\subset\Span\cI_t$.
    For any $\diag(M_1,M_2)\in\cS^{2n}$, by the spectral theorem, there exist orthonormal bases $\{v_i\}_{i=1}^n$ and $\{w_j\}_{j=1}^n$ and real numbers $\{\lambda_i\}_{i=1}^n$ and $\{\mu_j\}_{j=1}^n$ such that 
    \begin{align*}
        M_1=\sum_{i=1}^n\lambda_iv_iv_i^{\top},\quad M_2=\sum_{j=1}^n\mu_jw_jw_j^{\top}.
    \end{align*}
    Let $\xi_t=\frac{W(t)}{\sqrt{t}}$.
    Then $\xi_t\in L_{\sF_t}^2(\Omega;\dbR)$, $\dbE\xi_t=0$, and $\dbE\xi_t^2=1$.
    Then
    \begin{align*}
        S(v_i)=\diag(v_iv_i^{\top},0)\in\cI_t,\quad S(\xi_tw_j)=\diag(0,w_jw_j^{\top}),\quad\forall 1\leq i,j\leq n,
    \end{align*}
    which implies that 
    \begin{align*}
        \diag(M_1,M_2)=\sum_{i=1}^n\lambda_iS(v_i)+\sum_{j=1}^n\mu_jS(\xi_tw_j)\in\Span\cI_t.
    \end{align*}
    Therefore, $\cS^{2n}\subset\Span\cI_t$.
    This completes the proof.
\end{proof}

In view of equation \eqref{eq:MF-SDE-expectation-bolck}, we define the linear operator $\cL_{(\tA,\tC)}:\cS^{2n}\to\cS^{2n}$ by 
\begin{align}
\label{eq:cL}
    \cL_{(\tA,\tC)}(P)=\tA P+P\tA^{\top}+\tC P\tC^{\top},\quad\forall P\in\cS^{2n}.
\end{align}
The following lemma collects some properties of $\cL_{(\tA,\tC)}$.

\begin{lemma}
\label{lem:operator-L-adjoint}
    Let $\cL_{(\tA,\tC)}$ be defined by \eqref{eq:cL}.
    Then the following results hold.
    \begin{enumerate}[(i)]
        \item For any $M\triangleq\diag(M_1,M_2)\in\cS^{2n}$,
        \begin{align*}
        \cL_{(\tA,\tC)}^*(M)=\diag(\hA^{\top}M_1+M_1\hA+\hC^{\top}M_2\hC,A^{\top}M_2+M_2A+C^{\top}M_2C).
    \end{align*}
    \item For any $M\in\bar\cS_+^{2n}$ (respectively, $\cS_+^{2n}$), we have $e^{s\cL_{(\tA,\tC)}}(M),e^{s\cL_{(\tA,\tC)}^*}(M)\in\bar\cS_+^{2n}$ (respectively, $\cS_+^{2n}$) for any $s\geq0$.
    \end{enumerate}
\end{lemma}

\begin{proof}
    For simplicity, we write $\cL_{(\tA,\tC)}^*$ and  $\cL_{(\tA,\tC)}$ as $\cL^*$ and $\cL$, respectively.

    (i)
    For any $M\triangleq\diag(M_1,M_2)$ and $N\triangleq\diag(N_1,N_2)\in\cS^{2n}$, we have
    \begin{align*}
        &\lan\cL^*(M),N\ran=\lan M,\cL(N)\ran\\
        &=\lan\diag(M_1,M_2),\diag(\hA N_1+N_1\hA^{\top},AN_2+N_2A^{\top}+\hC N_1\hC^{\top}+CN_2C^{\top})\ran\\
        &=\tr[M_1(\hA N_1+N_1\hA^{\top})+M_2(AN_2+N_2A^{\top}+\hC N_1\hC^{\top}+CN_2C^{\top})]\\
        &=\tr[(\hA^{\top}M_1+M_1\hA+\hC^{\top}M_2\hC)N_1+(M_2A+A^{\top}M_2+C^{\top}M_2C)N_2]\\
        &=\lan\diag(\hA^{\top}M_1+M_1\hA+\hC^{\top}M_2\hC,M_2A+A^{\top}M_2+C^{\top}M_2C),\diag(N_1,N_2)\ran.
    \end{align*}
    This proves (i).

    (ii)
    We prove the assertions for the semigroup generated by $\cL$ and the adjoint case is analogous. 
    Let $M\triangleq\diag(M_1,M_2)\in\cS_+^{2n}$ and $Y(s)\triangleq\diag(Y_1(s),Y_2(s))=e^{s\cL_{(\tA,\tC)}}(M)$.
    Then $Y_1(s)$ and $Y_2(s)$ satisfy the ODEs
    \begin{align*}
        \begin{cases}
            \dot Y_1(s)=\hA Y_1(s)+Y_1(s)\hA^{\top},\\
            \dot Y_2(s)=AY_2(s)+Y_2(s)A^{\top}+CY_2(s)C^{\top}+\hC Y_1(s)\hC^{\top},\\
            Y_1(0)=M_1,\quad Y_2(0)=M_2.
        \end{cases}
    \end{align*}
    Applying \autoref{lem:representation-Lyapunov-equation} first to $Y_1(\cdot)$ and then using \eqref{eq:representation-Lyapunov-operator} for $Y_2(\cdot)$, we obtain $Y(s)\in\cS_+^{2n}$ for any $s\geq0$.
    The case $M\in\bar\cS_+^{2n}$ follows by the same argument.
    This completes the proof.
\end{proof}

Using the above properties, we now give equivalent characterizations of $L^2$-stability of system $[A,\bA,C,\bC]$ at positive initial times.

\begin{theorem}
\label{thm:stability-operator}
    Let $t>0$.
    The following statements are equivalent.
    \begin{enumerate}[(i)]
        \item System $[A,\bA,C,\bC]$ is $L^2$-stable at $t$.
        \item 
        $\sigma(\cL_{(\tA,\tC)})=\sigma(\cL_{(\tA,\tC)}^*)\subset\dbC_-$, where $\cL_{(\tA,\tC)}$ is defined by \eqref{eq:cL}.
        \item For any $M_1,M_2>0$, the system of equations
        \begin{equation*}
            \begin{cases}
                \hA Q_1+Q_1\hA^{\top}+M_1=0,\\
                AQ_2+Q_2A^{\top}+CQ_2C^{\top}+\hC Q_1\hC^{\top}+M_2=0
            \end{cases}
        \end{equation*}
        admits a unique solution $Q_1,Q_2>0$;
        \item There exist $Q_1,Q_2\in\dbS_+^n$ such that 
        \begin{align}
        \label{eq:Lyapunov-inequality-hC}
            \begin{cases}
                \hA Q_1+Q_1\hA^{\top}<0,\\
                AQ_2+Q_2A^{\top}+CQ_2C^{\top}+\hC Q_1\hC^{\top}<0.
            \end{cases}
        \end{align}
        \item There exist $Q_1,Q_2\in\dbS_+^n$ such that 
        \begin{align}
        \label{eq:Lyapunov-inequality-hc=0}
            \begin{cases}
                \hA Q_1+Q_1\hA^{\top}<0,\\
                AQ_2+Q_2A^{\top}+CQ_2C^{\top}<0.
            \end{cases}
        \end{align}
        \item System $[A^{\top},\bA^{\top},C^{\top},\bC^{\top}]$ is $L^2$-stable at $t$.
        \item For any $N_1,N_2\in\dbS_+^n$, the system of equations 
        \begin{align*}
            \begin{cases}
                \hA^{\top}P_1+P_1\hA+\hC^{\top}P_2\hC+N_1=0,\\
                A^{\top}P_2+P_2A+C^{\top}P_2C+N_2=0,
            \end{cases}
        \end{align*}
        admits a unique solution $P_1,P_2>0$.
        \item There exist $P_1,P_2\in\dbS_+^n$ such that
        \begin{align*}
            \begin{cases}
                \hA^{\top}P_1+P_1\hA+\hC^{\top}P_2\hC<0,\\
                A^{\top}P_2+P_2A+C^{\top}P_2C<0.
            \end{cases}
        \end{align*}
    \end{enumerate}
\end{theorem}

\begin{proof}
    For simplicity, we write $\cL_{(\tA,\tC)}^*$ and  $\cL_{(\tA,\tC)}$ as $\cL^*$ and $\cL$, respectively.
    
    (i) $\implies$ (ii).
    Let $\cY(\cdot;t,y)$ be the solution of the matrix-valued ODE 
    \begin{align}
    \label{eq:cY}
        \begin{cases}
            \dot\cY(s)=\cL(\cY(s)),\quad s\geq t,\\
            \cY(t)=y\in\cS^{2n}.
        \end{cases}
    \end{align}
    By \autoref{thm:stability-equivalence}, $\lim_{s\to\infty}|\cY(s;t,y)|=0$ for any $y\in\cI_t$.
    By the linearity of \eqref{eq:cY} and \autoref{lem:cS2n}, $\lim_{s\to\infty}|\cY(s;t,y)|=0$ for any $y\in\Span\cI_t=\cS^{2n}$.
   Hence $\sigma(\cL)=\sigma(\cL^*)\subset\dbC_-$.

    (ii) $\implies$ (i). 
    Under (ii), every solution $\cY(s;t,y)$ of \eqref{eq:cY} converges to zero as $s\to\infty$.
    In particular, this holds for all initial matrices in $\cI_t$, where $\cI_t$ is defined by \eqref{set:cI}.
    Hence, (i) follows from \autoref{thm:stability-equivalence}.

    (ii) $\implies$ (iii).
    Since $\sigma(\cL)\subset\dbC_-$, there exist constants $K,\alpha>0$ such that 
    \begin{align*}
        \|e^{(s-t)\cL}\|\leq Ke^{-\alpha (s-t)},\quad\forall s\geq t,
    \end{align*}
    where $\|\cdot\|$ is the operator norm induced by $|\cdot|$.
    Let $M=\diag(M_1,M_2)\in\cS_+^{2n}$.
    Then 
    \begin{align*}
        Q:=\int_t^{\infty}e^{(s-t)\cL}(M)ds
    \end{align*}
    is well-defined.
    By \autoref{lem:operator-L-adjoint} (ii), $e^{(s-t)\cL}(M)\in\cS_+^{2n}$ for any $s\geq t$ and then $Q\in\cS_+^{2n}$.
    Moreover, 
    \begin{align*}
        \cL(Q)&=\int_t^{\infty}\cL(e^{(s-t)\cL}(M))ds=\int_t^{\infty}\frac{d}{ds}(e^{(s-t)\cL}(M))ds\\
        &=\lim_{s\to\infty}e^{(s-t)\cL}(M)-M=-M.
    \end{align*}
    Since $0\notin\sigma(\cL)$, the operator $\cL$ is invertible, so $Q$ is unique.
    Thus, (iii) follows from the definition of $\cL$.

    (iii) $\implies$ (iv).
    Let $M=\diag(I,I)$. Then there exists $Q\in\cS_+^{2n}$ such that $\cL(Q)=-M<0$, which implies (iv) by the definition of $\cL$.

    (iv) $\implies$ (ii).
   By (iv), there exist $Q,R\in\cS_+^{2n}$ such that $\cL(Q)=-R$.
    Consider the system
    \begin{equation*}
    \begin{cases}
        \dot P(s)=\cL^*(P(s)),\quad s\geq0,\\
        P(0)\in\cS_+^{2n}.
    \end{cases}
    \end{equation*}
    By \autoref{lem:operator-L-adjoint} (ii), we have $P(s)=e^{s\cL^*}(P(0))\in\cS_+^{2n}$ for any $s\geq0$.
    Then,
    \begin{align*}
        0<\lan P(s),Q\ran\leq\lambda_{\max}(Q)\tr(P(s))\leq\sqrt{2n}\lambda_{\max}(Q)|P(s)|.
    \end{align*}
    Hence, by the above inequality, we have
    \begin{align*}
        \frac{d}{ds}\lan P(s),Q\ran&=\lan\cL^*(P(s)),Q\ran=\lan P(s),\cL(Q)\ran=-\lan P(s),R\ran\\
        &\leq-\lambda_{\min}(R)\tr(P(s))\leq-\lambda_{\min}(R)|P(s)|\leq-\frac{\lambda_{\min}(R)}{\sqrt{2n}\lambda_{\max}(Q)}\lan P(s),Q\ran.
    \end{align*}
    By Gronwall inequality, we have 
    \begin{align*}
        \lan P(s),Q\ran\leq e^{-ks}\lan P(0),Q\ran=e^{-ks}\tr(P(0)Q)\to0
    \end{align*}
    where $k=\frac{\lambda_{\min}(R)}{\sqrt{2n}\lambda_{\max}(Q)}>0$.
    On the other hand, we have
    \begin{align*}
        \lan P(s),Q\ran\geq\lambda_{\min}(Q)\tr(P(s))\geq\lambda_{\min}(Q)|P(s)|,
    \end{align*}
    which implies that $\lim_{s\to\infty}|P(s)|=0$ for any $P(0)\in\cS_+^{2n}$.
    Since $\cS^{2n}=\cS_+^{2n}-\cS_+^{2n}$, linearity implies that $\lim_{s\to\infty}|P(s)|=0$ for any $P(0)\in\cS^{2n}$. 
    Therefore, $\sigma(\cL^*)=\sigma(\cL)\subset\dbC_-$.

    (iv) $\implies$ (v).
    Obviously.

    (v) $\implies$ (iv).
    Let $Q_1,Q_2\in\dbS_+^n$ satisfy \eqref{eq:Lyapunov-inequality-hc=0}.
    For sufficiently small $\epsilon>0$, we have 
    \begin{align*}
        AQ_2+Q_2A^{\top}+CQ_2C^{\top}+\hC(\epsilon Q_1)\hC^{\top}<0.
    \end{align*}
    The first inequality of \eqref{eq:Lyapunov-inequality-hc=0} also remains valid after replacing $Q_1$ with $\epsilon Q_1$.
    Hence, the pair $(\epsilon Q_1,Q_2)$ satisfies \eqref{eq:Lyapunov-inequality-hC}.

    Now we have proved that statements (i)-(v) are equivalent.
    Next, we show that (i) $\iff$ (vi). 
    We just need to show that (i) $\implies$ (vi), and the converse follows by applying the same argument to the transposed system.
    Suppose that (i) holds.
    Define $\cL_0:\cS^{2n}\to\cS^{2n}$
    by
    \begin{align*}
        \cL_0(M)=\diag(\hA^{\top}M_1+M_1\hA,A^{\top}M_2+M_2A+C^{\top}M_2C),\quad M\triangleq\diag(M_1,M_2)\in\cS^{2n}.
    \end{align*}
    By the equivalence of (i) and (v), the $L^2$-stability of system $[A,\bA,C,\bC]$ at $t>0$ is independent of $\bC$. 
    Hence, replacing $\bC$ with $-C$, the resulting system remains $L^2$-stable.
    For this choice, $\hC=0$, and the operator $\cL^*$ coincides with $\cL_0$.
    By the equivalence of (i) and (ii), $\sigma(\cL_0)\subset\dbC_-$ and system $[A^{\top},\bA^{\top},C^{\top},-C^{\top}]$ is $L^2$-stable at $t$.
    Hence, system $[A^{\top},\bA^{\top},C^{\top},\bC^{\top}]$ is $L^2$-stable at $t$.

    The equivalence of (ii), (vii), and (viii) follows by applying the same arguments as those used to prove the equivalence of (ii), (iii), and (iv), with $\cL$ replaced by $\cL^*$.
 This completes the proof.
\end{proof}

We now consider the $L^2$-stability of system $[A,0,C,0]$, given by
\begin{align}
\label{eq:system-SDE}
    \begin{cases}
        dX(s)=AX(s)ds+CX(s)dW(s),\quad s\geq t,\\
        X(t)=\eta.
    \end{cases}
\end{align}
For simplicity, we denote system \eqref{eq:system-SDE} by $[A,C]$.
The following result provides equivalent characterizations of its $L^2$-stability.

\begin{proposition}
\label{prop:SDE-stable}
    Let $t\geq0$.
    The following statements are equivalent.
    \begin{enumerate}[(i)]
        \item System $[A,C]$ is $L^2$-stable at $t$.
        \item System $[A^{\top},C^{\top}]$ is $L^2$-stable at $t$.
        \item There exists $Q\in\dbS_+^n$ such that $AQ+QA^{\top}+CQC^{\top}<0$. 
        \item There exists $P\in\dbS_+^n$ such that $A^{\top}P+PA+C^{\top}PC<0$.
        \item $\sigma(\cL_{(A,C)})\subset\dbC_-$.
    \end{enumerate}
\end{proposition}

\begin{proof}
    We first show that (i)-(iv) are equivalent.
    For the case $t>0$, applying \autoref{thm:stability-operator} to system $[A,0,C,0]$, we obtain that (i) and (ii) are equivalent.
    Moreover, (i) is equivalent to the existence of $Q_1,Q_2\in\dbS_+^n$ such that 
    \begin{align*}
        \begin{cases}
            AQ_1+Q_1A^{\top}<0,\\
            AQ_2+Q_2A^{\top}+CQ_2C^{\top}<0,
        \end{cases}
    \end{align*}
    which is clearly equivalent to (iii).
    Similarly, (ii) and (iv) are equivalent.
    Hence, (i), (ii), (iii), and (iv) are equivalent when $t>0$.
    For $t=0$, by \cite[Theorem 3.2.3]{Sun-Yong2020} applied to $[A,C]$ and $[A^{\top},C^{\top}]$, respectively, we have (i) $\iff$ (iv) and (ii) $\iff$ (iii) .
    As shown above, (iii) and (iv) are equivalent.
    Hence, (i)-(iv) are equivalent also when $t=0$.
    
    To complete the proof, it suffices to show (i) $\implies$ (v) $\implies$ (iii).
    Suppose that (i) holds.
    Fix any $\eta=x\in\dbR^n$ and let $X(\cdot)$ be the solution of system \eqref{eq:system-SDE}.
    Then, by \autoref{thm:stability-equivalence},
    \begin{align*}
        \lim_{s\to\infty}|e^{(s-t)\cL_{(A,C)}}(xx^{\top})|=\lim_{s\to\infty}|\dbE[X(s;t,x)X(s;t,x)^{\top}]|\leq\lim_{s\to\infty}\dbE|X(s;t,x)|^2=0
    \end{align*}
    Since $\dbS^n=\Span\{xx^{\top}:x\in\dbR^n\}$, we obtain $\lim_{s\to\infty}|e^{(s-t)\cL_{(A,C)}}(P)|=0$ for any $P\in\dbS^n$.
    Hence, $\sigma(\cL_{(A,C)})\subset\dbC_-$.
    Conversely, suppose that (v) holds.
    By (v) and \autoref{lem:representation-Lyapunov-equation} (ii), $Q:=\int_0^{\infty}e^{s\cL_{(A,C)}}(I)ds\in\dbS_+^n$ is well-defined.
    Moreover,
    \begin{align*}
        \cL_{(A,C)}(Q)=\int_0^{\infty}\frac{d}{ds}(e^{s\cL_{(A,C)}}(I))ds=-I<0.
    \end{align*}
    This proves (iii) and completes the proof.
\end{proof}

\autoref{prop:SDE-stable} shows that $L^2$-stability of system $[A,C]$ is independent of the initial time.
Hence, we simply say that system $[A,C]$ is $L^2$-stable without specifying the initial time.
The following result characterizes the $L^2$-stability of system $[A,\bA,C,\bC]$ at positive initial times in terms of the Hurwitz stability of $\hA$ and the $L^2$-stability of system $[A,C]$.

\begin{proposition}
\label{prop:stable-t>0-independent-bC}
    Let $t>0$.
    System $[A,\bA,C,\bC]$ is $L^2$-stable at $t$ if and only if $\hA$ is Hurwitz and system $[A,C]$ is $L^2$-stable.
\end{proposition}

\begin{proof}
    The result follows directly from the equivalence of (i) and (v) in
    \autoref{thm:stability-operator}, \autoref{lem:A}, and \autoref{prop:SDE-stable}.
\end{proof}

\subsection{Stability at zero initial time}

In this subsection, we characterize the $L^2$-stability of system $[A,\bA,C,\bC]$ at zero initial time.
In this case, the initial state is deterministic, and \eqref{eq:A-barA-C-barC} takes the form
\begin{equation}
    \label{eq:A-barA-C-barC-t=0}
    \begin{cases}
        dX(s)=[AX(s)+\bar A\dbE X(s)]ds+[CX(s)+\bar C\dbE X(s)]dW(s),\quad s>0,\\
        X(0)=x\in\dbR^n.
    \end{cases}
\end{equation}
Since the initial state is deterministic, the state covariance matrix starts from zero and is driven by a nonhomogeneous term of the form $\hC P\hC^{\top}$, where $P\in\dbS^n$.
To describe the matrix directions generated by such terms, define
\begin{align*}
    \cZ=\Span\{\cL_{(A,C)}^i(\hC P\hC^{\top}):P\in\dbS^n,i=0,1,2,\cdots\}.
\end{align*}
By construction, $\cZ$ is an $\cL_{(A,C)}$-invariant subspace of $\dbS^n$.
We also introduce the set of initial states that generate square-integrable solutions of system $[A,C]$ on $[0,\infty)$, see \cite{zuo2026}.
Define
    \begin{align*}
        \cD\equiv\cD[A,C]\triangleq\left\{y\in\dbR^n:\dbE\int_0^{\infty}|Y(s;y)|^2ds<\infty\right\},
    \end{align*}
where $Y(\cdot;y)$ is the solution of 
    \begin{align*}
        dY(s)=AY(s)ds+CY(s)dW(s),\quad Y(0)=y.
    \end{align*}
With these definitions, we can now state the following equivalent characterizations of $L^2$-stability at zero initial time.

\begin{theorem}
\label{thm:stable-t=0}
    The following statements are equivalent.
    \begin{enumerate}[(i)]
        \item System $[A,\bA,C,\bC]$ is $L^2$-stable at $t=0$.
        \item There exist $Q_1\in\dbS_+^n,Q_2\in\bar\dbS_+^n$ such that 
        \begin{align}
        \label{eq:stable-t=0-characterization}
            \begin{cases}
                \hA Q_1+Q_1\hA^{\top}<0,\\
                AQ_2+Q_2A^{\top}+CQ_2C^{\top}+\hC Q_1\hC^{\top}\leq0.
            \end{cases}
        \end{align}
        \item $\sigma(\hA)\subset\dbC_-$, $\sigma(\cL_{(A,C)}|_{\cZ})\subset\dbC_-$.
        \item $\sigma(\hA)\subset\dbC_-$ and $\im\hC\subset\cD$.
    \end{enumerate}
\end{theorem}

\begin{proof}
    For simplicity, we write $\cL=\cL_{(A,C)}$.

    (i) $\implies$ (ii).
    By \autoref{prop:hA}, $\sigma(\hA)\subset\dbC_-$.
    Then 
    \begin{align*}
        Q_1\triangleq\int_0^{\infty}e^{s\hA}e^{s\hA^{\top}}ds\in\dbS_+^n
    \end{align*}
    is well-defined and  
    \begin{align*}
        \hA Q_1+Q_1\hA^{\top}=\int_0^{\infty}\frac{d}{ds}(e^{s\hA}e^{s\hA^{\top}})ds=\lim_{s\to\infty}e^{s\hA}e^{s\hA^{\top}}-I=-I<0.
    \end{align*}
    It remains to show the second inequality in \eqref{eq:stable-t=0-characterization}.
    Let $e_1,\cdots,e_n$ be the standard basis of $\dbR^n$.
    Set $X_i(\cdot)\equiv X(\cdot;e_i)$ for any $1\leq i\leq n$ and
   \begin{align*}
       P(s)\triangleq\sum_{i=1}^n\dbE\{[X_i(s)-\dbE X_i(s)][X_i(s)-\dbE X_i(s)]^{\top}\},\quad\forall s\geq0.
   \end{align*}
   Then $P(\cdot)$ satisfies the ODE
    \begin{align}
    \label{eq:stable-t=0-P}
        \begin{cases}
            \dot P(s)=\cL(P(s))+\hC e^{s\hA}e^{s\hA^{\top}}\hC^{\top},\quad s\geq0,\\
            P(0)=0.
        \end{cases}
    \end{align}
    Since
    \begin{align*}
        \int_0^{\infty}|P(s)|ds\leq\int_0^{\infty}\tr P(s)ds=\sum_{i=1}^n\int_0^{\infty}\dbE|X_i(s)-\dbE X_i(s)|^2ds\leq\sum_{i=1}^n\int_0^{\infty}\dbE|X_i(s)|^2ds<\infty,
    \end{align*}
    it follows that
    \begin{align*}
        Q_2\triangleq\int_0^{\infty}P(s)ds\in\bar\dbS_+^n
    \end{align*}
    is well-defined.
    Integrating \eqref{eq:stable-t=0-P} on $[0,T]$, we obtain
    \begin{align}
    \label{eq:stable-t=0-P(T)}
        P(T)=\cL\left(\int_0^TP(s)ds\right)+\hC\int_0^Te^{s\hA}e^{s\hA^{\top}}ds\hC^{\top}.
    \end{align}
    By (i) and \autoref{thm:stability-equivalence}, $\lim_{s\to\infty}P(s)=0$.
    Hence, letting $T\to\infty$ in \eqref{eq:stable-t=0-P(T)}, we obtain
    \begin{align*}
        \cL(Q_2)+\hC Q_1\hC^{\top}=0,
    \end{align*}
    which proves the second inequality in \eqref{eq:stable-t=0-characterization}.
    Thus (ii) holds.

   (ii) $\implies$ (iii).
   Suppose that $Q_1\in\dbS_+^n$ and $Q_2\in\bar\dbS_+^n$ satisfy \eqref{eq:stable-t=0-characterization}.
    The first inequality in \eqref{eq:stable-t=0-characterization}, together with \autoref{lem:A}, implies $\sigma(\hA)\subset\dbC_-$.
    By the second inequality in \eqref{eq:stable-t=0-characterization} and \autoref{lem:representation-Lyapunov-equation} (ii), we obtain
    \begin{align*}
        0\leq e^{s\cL}(G)\leq-e^{s\cL}(\cL(Q_2))=-\frac{d}{ds}e^{s\cL}(Q_2),
    \end{align*}
    where $G\triangleq\hC Q_1\hC^{\top}$.
    Integrating the above inequality over $[0,T]$, we obtain
    \begin{align*}
        0\leq\int_0^Te^{s\cL}(G)ds\leq Q_2-e^{T\cL}(Q_2)\leq Q_2.
    \end{align*}
    Taking traces and letting $T\to\infty$, we obtain
\begin{align*}
    \int_0^{\infty}|e^{s\cL}(G)|ds\leq\int_0^{\infty}\tr e^{s\cL}(G)ds\leq\tr(Q_2)<\infty.
\end{align*}
By \cite[Lemma 2.2]{zuo2026}, $\lim_{s\to\infty}|e^{s\cL}(G)|=0$.
For any $P\in\bar\dbS_+^n$, there exists $\alpha>0$ such that $0\leq P\leq \alpha Q_1$.
Then, by \autoref{lem:representation-Lyapunov-equation} (ii), we have 
\begin{align*}
    0\leq e^{s\cL}(\hC P\hC^{\top})\leq\alpha e^{s\cL}(\hC Q_1\hC^{\top})=\alpha e^{s\cL}(G),
\end{align*}
which implies that
\begin{align*}
    |e^{s\cL}(\hC P\hC^{\top})|\leq\tr e^{s\cL}(\hC P\hC^{\top})\leq\alpha\tr e^{s\cL}(G)\leq\alpha\sqrt{n}|e^{s\cL}(G)|\to0.
\end{align*}
Since every symmetric matrix is the difference of two positive semidefinite matrices, the above convergence extends by linearity to every $P\in\dbS^n$.
Since $\cL$ commutes with $e^{s\cL}$, we also have 
\begin{align*}
    \lim_{s\to\infty}|e^{s\cL}\cL^i(\hC P\hC^{\top})|=\lim_{s\to\infty}|\cL^ie^{s\cL}(\hC P\hC^{\top})|\leq\lim_{s\to\infty}\|\cL^i\||e^{s\cL}(\hC P\hC^{\top})|=0,\quad\forall i\in\dbN.
\end{align*}
Therefore, by linearity and the definition of $\cZ$, $\lim_{s\to\infty}|e^{s\cL}(P)|=0$ for any $P\in\cZ$.
Since $\cZ$ is $\cL$-invariant and finite-dimensional, $\sigma(\cL|_{\cZ})\subset\dbC_-$.

(iii) $\implies$ (iv).
We only need to show $\im\hC\subset\cD$.
Fix any $x\in\dbR^n$.
Let $y=\hC x$.
Then $yy^{\top}=\hC xx^{\top}\hC^{\top}\in\cZ$.
Moreover,
\begin{align*}
    \dbE[Y(s;y)Y(s;y)^{\top}]=e^{s\cL}(yy^{\top}).
\end{align*}
Since $\sigma(\cL|_{\cZ})\subset\dbC_-$, $Y(\cdot;y)\in L_{\dbF}^2(0,\infty;\dbR^n)$.
Hence $y\in\cD$ and $\im\hC\subset\cD$.

(iv) $\implies$ (i).
Let $X(\cdot)\equiv X(\cdot,x)$ for any fixed $x\in\dbR^n$.
Denote $X_1(\cdot)=\dbE X(\cdot)$ and $X_2(\cdot)=X(\cdot)-\dbE X(\cdot)$.
Then $X_1(\cdot)$ and $X_2(\cdot)$ satisfy
\begin{align*}
    \begin{cases}
        dX_1(s)=\hA X_1(s)ds,\quad X_1(0)=x,\\
        dX_2(s)=AX_2(s)ds+[CX_2(s)+\hC X_1(s)]dW(s),\quad X_2(0)=0.
    \end{cases}
\end{align*}
Since $\sigma(\hA)\subset\dbC_-$, $X_1(\cdot)\in L_{\dbF}^2(0,\infty;\dbR^n)$.
It remains to show that $X_2(\cdot)\in L_{\dbF}^2(0,\infty;\dbR^n)$.
Let $r\triangleq\dim\cD$.
If $r=0$, then $\hC=0$ and $X_2(\cdot)\equiv0$.
Hence, $X(\cdot)\in L_{\dbF}^2(0,\infty;\dbR^n)$.
If $r=n$, system $[A,C]$ is $L^2$-stable.
By \cite[Proposition 3.2.4]{Sun-Yong2020}, $X_2(\cdot)\in L_{\dbF}^2(0,\infty;\dbR^n)$ and $X(\cdot)\in L_{\dbF}^2(0,\infty;\dbR^n)$.
We now consider the case $0<r<n$.
Let $V\in\dbR^{n\times r}$ be a matrix whose columns form an orthonormal basis of $\cD$.
Define 
\begin{align*}
    A_1=V^{\top}AV,\quad C_1=V^{\top}CV,\quad\hC_1=V^{\top}\hC.
\end{align*}
By \cite[Theorem 3.3]{zuo2026}, system $[A_1,C_1]$ is $L^2$-stable and $\cD$ is invariant under both $A$ and $C$.
Let $\eta$ solve the following SDE:
\begin{align*}
    d\eta=A_1\eta ds+(C_1\eta+\hC_1X_1)dW,\quad\eta(0)=0.
\end{align*}
Since $VV^{\top}$ is the orthogonal projection on $\cD$ and $\im\hC\subset\cD$, we obtain
\begin{align*}
    VV^{\top}AV=AV,\quad VV^{\top}CV=CV,\quad VV^{\top}\hC=\hC.
\end{align*}
Hence,
\begin{align*}
    d(V\eta)&=VA_1\eta ds+(VC_1\eta+V\hC_1X_1)dW\\
    &=A(V\eta)ds+[C(V\eta)+\hC X_1]dW,
\end{align*}
which, by uniqueness, implies that $X_2(\cdot)=V\eta(\cdot)$.
By \cite[Proposition 3.2.4]{Sun-Yong2020}, $\eta(\cdot)\in L_{\dbF}^2(0,\infty;\dbR^r)$ and hence $X_2(\cdot)\in L_{\dbF}^2(0,\infty;\dbR^n)$.
Thus (i) holds.
This completes the proof.
\end{proof}

\begin{remark}
    The conditions (iii) and (iv) in \autoref{thm:stable-t=0} can be checked in finitely many steps.
    By \cite[Theorem 3.2]{zuo2026}, the subspace $\cD$ can be computed by finitely many steps, making condition (iv) verifiable.
    For condition (iii), let $\nu=\dim\dbS^n$ and choose a basis $E_1,\cdots,E_{\nu}$ of $\dbS^n$.
    By linearity and the Cayley-Hamilton theorem, we obtain 
    \begin{align*}
        \cZ=\Span \{\cL_{(A,C)}^i(\hC E_j\hC^{\top}):1\leq j\leq\nu,0\leq i\leq\nu-1\}.
    \end{align*}
    Therefore, $\cZ$ and a matrix representation of $\cL_{(A,C)}|_{\cZ}$ can be computed in finitely many steps, reducing the spectral condition to an eigenvalue test of a matrix.
\end{remark}

It follows from \autoref{thm:stability-operator} and \autoref{thm:stable-t=0} that $L^2$-stability at a positive initial time implies $L^2$-stability at time zero.
The following example shows that the converse does not hold.

\begin{example}
\label{example:one-dimension}
    For the one-dimensional case, take 
    \begin{align*}
        A=1,\quad\bA=-2,\quad C=\bC=0.
    \end{align*}
    Since $\hA=-1<0$ and $\cZ=\{0\}$, system $[A,\bA,C,\bC]$ is $L^2$-stable at $t=0$ by \autoref{thm:stable-t=0}.
    However,
    \begin{align*}
        AQ_2+Q_2A+CQ_2C^{\top}=2Q_2>0,\quad\forall Q_2>0.
    \end{align*}
    Thus, system $[A,\bA,C,\bC]$ is not $L^2$-stable at any $t>0$ by \autoref{thm:stability-operator} (iv).
\end{example}

For any $t>0$, \autoref{thm:stability-operator} shows that system $[A,\bA,C,\bC]$ is $L^2$-stable at $t$ if and only if system $[A^{\top},\bA^{\top},C^{\top},\bC^{\top}]$ is $L^2$-stable at $t$.
However, this equivalence does not hold at $t=0$, as demonstrated by the following example.
\begin{example}
    Let
    \begin{align*}
        A=
        \begin{pmatrix}
            1&0\\0&-1
        \end{pmatrix},\quad
        \bA=
        \begin{pmatrix}
            -2&0\\0&0
        \end{pmatrix},\quad
        C=
        \begin{pmatrix}
            0&0\\0&0
        \end{pmatrix},\quad
        \bC=
        \begin{pmatrix}
            0&0\\1&0
        \end{pmatrix}.
    \end{align*}
    Then $\hA=-I$ and $\hC=
    \begin{pmatrix}
        0&0\\1&0
    \end{pmatrix}$.
    Let $E_{11}=
    \begin{pmatrix}
        1&0\\0&0
    \end{pmatrix}
    $ and $E_{22}=
    \begin{pmatrix}
        0&0\\0&1
    \end{pmatrix}
    $.
    For an arbitrary $P=
    \begin{pmatrix}
        p_{11}&p_{12}\\
        p_{12}&p_{22}
    \end{pmatrix}
    \in\dbS^2$, we have 
    \begin{align*}
        &\hC P\hC^{\top}=p_{11}E_{22},\quad\cL_{(A,C)}(E_{22})=-2E_{22},\\
        &\hC^{\top}P\hC=p_{22}E_{11},\quad\cL_{(A^{\top},C^{\top})}(E_{11})=2E_{11}.
    \end{align*}
    Therefore, $\sigma(\cL_{(A,C)}|_{\cZ})=\{-2\}$ and $\sigma(\cL_{(A^{\top},C^{\top})}|_{\cZ_1})=\{2\}$, where $\cZ_1$ is defined as 
    \begin{align*}
        \cZ_1=\Span\{\cL_{(A^{\top},C^{\top})}^i(\hC^{\top}P\hC):P\in\dbS^2,i=0,1,2,\cdots\}.
    \end{align*}
    It follows from \autoref{thm:stable-t=0} (iii) that system $[A,\bA,C,\bC]$ is $L^2$-stable at $t=0$ but system $[A^{\top},\bA^{\top},C^{\top},\bC^{\top}]$ is not $L^2$-stable at $t=0$.
\end{example}

After characterizing $L^2$-stability of the homogeneous system \eqref{eq:A-barA-C-barC}, we now consider square-integrable solutions of the following uncontrolled nonhomogeneous system:
\begin{align}
    \label{eq:non-homogenuous-t>0}
    \begin{cases}
        dX(s)=[AX(s)+\bA\dbE X(s)+\varphi(s)]ds+[CX(s)+\bC\dbE X(s)+\rho(s)]dW(s),\quad s\geq t,\\
        X(t)=\eta.
    \end{cases}
\end{align}

\begin{theorem}
\label{thm:stable-nonhomogeneous}
    Let $t\geq0$.
    The following statements are equivalent.
    \begin{enumerate}[(i)]
        \item For every $\varphi,\rho\in L_{\dbF}^2(t,\infty;\dbR^n)$ and every $\eta\in L_{\sF_t}^2(\Omega;\dbR^n)$, system \eqref{eq:non-homogenuous-t>0} admits a unique solution $X(\cdot)\in\cX[t,\infty)$.
        \item $\hA$ is stable and system $[A,C]$ is $L^2$-stable.
    \end{enumerate}
    In this case, there exists a constant $K>0$, independent of $\eta,\varphi,\rho$, such that
    \begin{align}
    \label{eq:estimate}
        \dbE\int_t^{\infty}|X(s)|^2ds\leq K\left[\dbE|\eta|^2+\dbE\int_t^{\infty}|\varphi(s)|^2+|\rho(s)|^2ds\right].
    \end{align}
\end{theorem}

\begin{proof}
    (ii) $\implies$ (i).
    Suppose that $\hA$ is stable and system $[A,C]$ is $L^2$-stable.
    By \autoref{prop:stable-t>0-independent-bC} and \autoref{thm:stability-operator} (vii), there exist $P_1,P_2\in\dbS_+^n$ such that
    \begin{align}
    \label{eq:nonhomogeneous-Lyapunov}
        \begin{cases}
            \hA^{\top}P_1+P_1\hA+\hC^{\top}P_2\hC+I=0,\\
            A^{\top}P_2+P_2A+C^{\top}P_2C+I=0.
        \end{cases}
    \end{align}
    Standard finite-horizon well-posedness gives a unique solution $X(\cdot)$ of \eqref{eq:non-homogenuous-t>0} on every finite interval.
    Let $X_1(\cdot)\triangleq\dbE X(\cdot)$ and $X_2(\cdot)\triangleq X(\cdot)-\dbE X(\cdot)$.
    Then $X_1$ and $X_2$ satisfy
    \begin{align*}
        \begin{cases}
            dX_1=(\hA X_1+\dbE\varphi)ds,\quad X_1(t)=\dbE\eta,\\
            dX_2=[AX_2+\varphi-\dbE\varphi]ds+[CX_2+\hC X_1+\rho]dW,\quad X_2(t)=\eta-\dbE\eta.
        \end{cases}
    \end{align*}
    Let $V(s)\triangleq\dbE[X_2(s)^{\top}P_2X_2(s)]+X_1(s)^{\top}P_1X_1(s)$ for any $s\geq t$.
    Since $X_1$ is deterministic and $\dbE X_2(\cdot)\equiv0$, It\^o's formula and \eqref{eq:nonhomogeneous-Lyapunov} yield
    \begin{align*}
        \dot V(s)=&\dbE[X_2^{\top}(A^{\top}P_2+P_2A+C^{\top}P_2C)X_2+X_1^{\top}(\hA^{\top}P_1+P_1\hA+\hC^{\top}P_2\hC)X_1]\\
        &+2\dbE(\varphi^{\top}P_2X_2)+2\dbE(\rho^{\top}P_2CX_2)+2X_1^{\top}\hC^{\top}P_2\dbE\rho+2X_1^{\top}P_1\dbE\varphi+\dbE(\rho^{\top}P_2\rho)\\
        \leq&-\dbE|X_2|^2-|X_1|^2+4|P_2|^2\dbE|\varphi|^2+\frac{1}{4}\dbE|X_2|^2+4|P_2C|^2\dbE|\rho|^2+\frac{1}{4}\dbE|X_2|^2\\
        &+4|\hC^{\top}P_2|^2\dbE|\rho|^2+\frac{1}{4}\dbE|X_1|^2+4|P_1|^2\dbE|\varphi|^2+\frac{1}{4}\dbE|X_1|^2+|P_2|\dbE|\rho|^2\\
        =&-\frac{1}{2}\dbE|X|^2+k_1\dbE|\varphi|^2+k_2\dbE|\rho|^2,
    \end{align*}
    where $k_1=4|P_2|^2+4|P_1|^2$, $k_2=4|P_2C|^2+|P_2|+4|\hC^{\top}P_2|^2$.
    Integrating the above inequality on $[t,T]$, we obtain
    \begin{align*}
        V(T)+\frac{1}{2}\dbE\int_t^T|X(s)|^2ds\leq V(t)+k_1\dbE\int_t^T|\varphi(s)|^2ds+k_2\dbE\int_t^T|\rho(s)|^2ds.
    \end{align*}
    Since $V(T)\geq0$ and $V(t)\leq\lambda\dbE|\eta|^2$, where $\lambda=\max\{\lambda_{\max}(P_1),\lambda_{\max}(P_2)\}>0$, letting $T\to\infty$ gives \eqref{eq:estimate} with $K=2\max\{\lambda,k_1,k_2\}$.
    Thus, $X(\cdot)\in\cX[t,\infty)$ and (i) holds.

    (i) $\implies$ (ii).
    Taking $\varphi=\rho=0$, we see that system $[A,\bA,C,\bC]$ is $L^2$-stable at $t$.
    For $t>0$, (ii) follows from \autoref{prop:stable-t>0-independent-bC}.
    We therefore consider $t=0$, in which case $\hA$ is stable by \autoref{prop:hA}.
    Suppose, for a contradiction, that system $[A,C]$ is not $L^2$-stable.
    By \autoref{prop:SDE-stable}, $\gamma\triangleq\max\{\Re\lambda:\lambda\in\sigma(\cL_{(A,C)})\}\geq0$.
    By \cite[Propositions 7 and 8]{damm2007}, there exists $H\in\bar\dbS_+^n\setminus\{0\}$ such that $\cL_{(A,C)}^*(H)=\gamma H$.
    Choose $v\in\dbR^n$ such that $v^{\top}Hv>0$, and let $X(\cdot)\in\cX[0,\infty)$ be the solution of \eqref{eq:non-homogenuous-t>0} with $\eta=0$, $\varphi=0$, and $\rho(s)=v1_{[0,1]}(s)$.
    Since $\dbE X(s)\equiv0$ and $\rho$ is deterministic, It\^o's formula and the variation-of-constants formula show that $Y(s)\triangleq\dbE[X(s)X(s)^{\top}]$ admits the representation
    \begin{align*}
        Y(s)=\int_0^1e^{(s-r)\cL_{(A,C)}}(vv^{\top})dr,\quad s\geq1.
    \end{align*}
    Using $\cL_{(A,C)}^*(H)=\gamma H$, we obtain, for any $s\geq1$,
    \begin{align*}
        \lan H,Y(s)\ran=\int_0^1\lan H,e^{(s-r)\cL_{(A,C)}}(vv^{\top})\ran dr=\int_0^1e^{(s-r)\gamma}dr\lan H,vv^{\top}\ran\geq v^{\top}Hv>0.
    \end{align*}
    On the other hand, since $H,Y(s)\in\bar\dbS_+^n$,
    \begin{align}
        \lan H,Y(s)\ran=\tr(HY(s))\leq\lambda_{\max}(H)\tr Y(s)=\lambda_{\max}(H)\dbE|X(s)|^2,
    \end{align}
    where $\lambda_{\max}(H)>0$.
    Combining these inequalities, we obtain 
    \begin{align*}
        \dbE|X(s)|^2\geq\frac{v^{\top}Hv}{\lambda_{\max}(H)}>0,\quad\forall s\geq1.
    \end{align*}
   Hence, $\int_1^{\infty}\dbE|X(s)|^2ds=\infty$, which contradicts $X(\cdot)\in\cX[0,\infty)$. 
    Thus, system $[A,C]$ is $L^2$-stable.
    The proof is done.
\end{proof}

For $t>0$, \autoref{prop:stable-t>0-independent-bC} and \autoref{thm:stable-nonhomogeneous} show that $L^2$-stability of system $[A,\bA,C,\bC]$ at $t$ guarantees a unique solution of the nonhomogeneous system \eqref{eq:non-homogenuous-t>0} in $\cX[t,\infty)$.
The following example shows that this implication can fail at $t=0$.

\begin{example}
\label{example:stable-nonhomogeneous}
    Consider the one-dimensional system
     \begin{align*}
        \begin{cases}
            dX(s)=[X(s)-2\dbE X(s)]ds+1_{[0,1]}(s)dW(s),\\
            X(0)=0.
        \end{cases}
    \end{align*}
    The corresponding homogeneous system $[1,-2,0,0]$ is $L^2$-stable at $t=0$ by \autoref{example:one-dimension}.
    Since $\dbE X(s)\equiv0$, the equation reduces to $dX(s)=X(s)ds+1_{[0,1]}(s)dW(s)$, which implies that
    \begin{align*}
        X(s)=
        \begin{cases}
            e^s\int_0^se^{-r}dW(r),\quad 0\leq s\leq1,\\
            e^s\int_0^1e^{-r}dW(r),\quad s\geq1.
        \end{cases}
    \end{align*}
    By It\^o's isometry, for $s>1$, we have $\dbE|X(s)|^2=\frac{e^2-1}{2}e^{2(s-1)}$.
    Consequently, $X(\cdot)\notin\cX[0,\infty)$.
\end{example}

\section{Stabilizability}
\label{sec:stabilizability}

As shown in \autoref{sec:stability}, the $L^2$-stability properties at  positive initial times and zero initial time are different.
Accordingly, we consider $L^2$-stabilizability in these two cases separately in this section.
For any $\Theta_1,\Theta_2\in\dbR^{m\times n}$, we write
\begin{align*}
    \begin{cases}
        \hA_{\Theta_1}=\hA+\hB\Theta_1,\quad A_{\Theta_2}=A+B\Theta_2,\\
        \hC_{\Theta_1}=\hC+\hD\Theta_1,\quad C_{\Theta_2}=C+D\Theta_2.
    \end{cases}
\end{align*}

\subsection{Stabilizability at positive initial times}

We first consider the $L^2$-stabilizability of system $[A,\bA,C,\bC;B,\bB,D,\bD]$ at positive initial times.
The following result follows from \autoref{thm:stability-operator} and \autoref{prop:stable-t>0-independent-bC}.

\begin{proposition}
\label{prop:stabilizable-t>0}
    Let $t>0$.
    The following statements are equivalent.
    \begin{enumerate}[(i)]
        \item System $[A,\bA,C,\bC;B,\bB,D,\bD]$ is $L^2$-stabilizable at $t$.
        \item System $[A,\bA,C,0;B,\bB,D,0]$ is $L^2$-stabilizable at $t$.
        \item There exist $\Theta_1,\Theta_2\in\dbR^{m\times n}$ such that, for any $M_1,M_2\in\dbS_+^n$, the following system of equations 
        \begin{equation*}
            \begin{cases}
                \hA_{\Theta_1}Q_1+Q_1\hA_{\Theta_1}^{\top}+M_1=0,\\
                A_{\Theta_2}Q_2+Q_2A_{\Theta_2}^{\top}+C_{\Theta_2}Q_2C_{\Theta_2}^{\top}+M_2=0
            \end{cases}
        \end{equation*}
        admits a unique solution $Q_1,Q_2\in\dbS_+^n$.
        \item There exist $\Theta_1,\Theta_2\in\dbR^{m\times n}$ and $Q_1,Q_2\in\dbS_+^n$ such that 
        \begin{equation*}
            \begin{cases}
                \hA_{\Theta_1}Q_1+Q_1\hA_{\Theta_1}^{\top}<0,\\
                A_{\Theta_2}Q_2+Q_2A_{\Theta_2}^{\top}+C_{\Theta_2}Q_2C_{\Theta_2}^{\top}<0.
            \end{cases}
        \end{equation*}
    \end{enumerate}
    Consequently, $L^2$-stabilizability of system $[A,\bA,C,\bC;B,\bB,D,\bD]$ at $t>0$ is independent of $\bC$ and $\bD$.
    Moreover, system $[A,\bA,C,\bC;B,\bB,D,\bD]$ and system $[A,\bA,C,0;B,\bB,D,0]$ have the same set of stabilizers. 
\end{proposition}

\begin{proof}
    For any $\Theta_1,\Theta_2\in\dbR^{m\times n}$, \autoref{prop:stable-t>0-independent-bC} shows that $(\Theta_1,\Theta_2)\in\sS_t$ if and only if $\hA_{\Theta_1}$ is stable and system $[A_{\Theta_2},C_{\Theta_2}]$ is $L^2$-stable.
    These conditions do not involve $\bC$ or $\bD$.
    Hence, (i) and (ii) are equivalent, and the two systems have the same set of stabilizers.

    Next, we establish the equivalence of (i), (iii), and (iv).
    Since $\sS_t$ is independent of $\bC$ and $\bD$, we may take $\bC=-C$ and $\bD=-D$.
    Then $\hC=0$ and $\hD=0$, and the desired equivalence follows by applying \autoref{thm:stability-operator} (i),(iii), and (iv) to the closed-loop system.
\end{proof}

The following theorem establishes the equivalence between open-loop and closed-loop $L^2$-stabilizability at positive initial times and characterizes these properties in terms of algebraic Riccati equations.

\begin{theorem}
\label{thm:stabilizability-Riccati}
    Let $t>0$.
    The following statements are equivalent.
    \begin{enumerate}[(i)]
        \item System $[A,\bA,C,\bC;B,\bB,D,\bD]$ is $L^2$-stabilizable at $t$.
        \item $\cU(t,\eta)\neq\emptyset$ for any $\eta\in L_{\sF_t}^2(\Omega;\dbR^n)$.
        \item For any (equivalently, some) $M_1,M_2\in\dbS_+^n,N_1,N_2\in\dbS_+^m$, the following system of algebraic Riccati equations
        \begin{align}
        \label{eq:algebraic-Riccati}
    \begin{cases}
        \hA^{\top}P_1+P_1\hA+\hC^{\top}P_2\hC+M_1\\
        \qquad-(P_1\hB+\hC^{\top}P_2\hD)(N_1+\hD^{\top}P_2\hD)^{-1}(\hB^{\top}P_1+\hD^{\top}P_2\hC)=0,\\
        A^{\top}P_2+P_2A+C^{\top}P_2C+M_2\\
        \qquad-(P_2B+C^{\top}P_2D)(N_2+D^{\top}P_2D)^{-1}(B^{\top}P_2+D^{\top}P_2C)=0,
    \end{cases}
\end{align}
admits a solution $P_1,P_2\in\dbS_+^n$.
\item For any (equivalently, some) $M_1,M_2\in\dbS_+^n,N_1,N_2\in\dbS_+^m$, the algebraic Riccati equations
        \begin{align}
        &\hA^{\top}P_1+P_1\hA+M_1-P_1\hB N_1^{-1}\hB^{\top}P_1=0,\label{eq:Riccati-hA-hB}
        \\
        &A^{\top}P_2+P_2A+C^{\top}P_2C+M_2-(P_2B+C^{\top}P_2D)(N_2+D^{\top}P_2D)^{-1}(B^{\top}P_2+D^{\top}P_2C)=0,\label{eq:Riccati-A-B-C-D}
\end{align}
admit solutions $P_1,P_2\in\dbS_+^n$, respectively.
    \end{enumerate}
    In this case, for any $\bC\in\dbR^{n\times n}$ and $\bD\in\dbR^{n\times m}$, $\Theta=(\Theta_1,\Theta_2)$ defined by
    \begin{align}
        &\Theta_1=-N_1^{-1}\hB^{\top}P_1,\label{eq:stabilizer-hA-hB}\\
        &\Theta_2=-(N_2+D^{\top}P_2D)^{-1}(B^{\top}P_2+D^{\top}P_2C)\label{eq:stabilizer-A-B-C-D}
\end{align}
is a stabilizer of system $[A,\bA,C,\bC;B,\bB,D,\bD]$, where $P_1$ and $P_2$ are positive definite solutions of \eqref{eq:Riccati-hA-hB} and \eqref{eq:Riccati-A-B-C-D}, respectively.
\end{theorem}

\begin{proof}
    (i) $\implies$ (ii).
    Fix any $\eta\in L_{\sF_t}^2(\Omega;\dbR^n)$.
    Let $(\Theta_1,\Theta_2)\in\sS_t$, $X_{\Theta}(\cdot)\in\cX[t,\infty)$ be the solution of \eqref{eq:closed-loop-system} and $u=\Theta_1\dbE X_{\Theta}+\Theta_2(X_{\Theta}-\dbE X_{\Theta})\in L_{\dbF}^2(t,\infty;\dbR^m)$.
    Then uniqueness yields $X(\cdot;t,\eta,u)=X_{\Theta}(\cdot)$.
    Therefore, $u\in\cU(t,\eta)$.
    Since $\eta$ was arbitrary, (ii) follows.

(ii) $\implies$ (iii).
Suppose that $M_1,M_2\in\dbS_+^n$ and $N_1,N_2\in\dbS_+^m$.
Fix $\eta\in L_{\sF_t}^2(\Omega;\dbR^n)$.
Then there exists $u\in L_{\dbF}^2(t,\infty;\dbR^m)$ such that $X(\cdot)\triangleq X(\cdot;t,\eta,u)\in\cX[t,\infty)$.
Hence, 
\begin{align*}
    J(t,\eta;u)\triangleq\dbE\int_t^{\infty}[&\lan M_2(X-\dbE X),X-\dbE X\ran+\lan M_1\dbE X,\dbE X\ran\\
    &+\lan N_2(u-\dbE u),u-\dbE u\ran+\lan N_1\dbE u,\dbE u\ran]ds<\infty.
\end{align*}
Fix any $T>t$.
Let $V_T(t,\eta)\triangleq\inf_{v\in L_{\dbF}^2(t,T;\dbR^m)}J_T(t,\eta;v)$, where 
\begin{align*}
    J_T(t,\eta;v)\triangleq\dbE\int_t^T[&\lan M_2(X(s;t,\eta,v)-\dbE X(s;t,\eta,v)),X(s;t,\eta,v)-\dbE X(s;t,\eta,v)\ran\\
    &+\lan M_1\dbE X(s;t,\eta,v),\dbE X(s;t,\eta,v)\ran+\lan N_2(v-\dbE v),v-\dbE v\ran+\lan N_1\dbE v,\dbE v\ran]ds.
\end{align*}
Applying \cite[Corollary 3.4.7]{Sun-Yong2020b} and reversing the time variable, we obtain
\begin{align*}
    V_T(t,\eta)=\dbE\lan P_2(T)(\eta-\dbE\eta),\eta-\dbE\eta\ran+\lan P_1(T)\dbE\eta,\dbE\eta\ran,
\end{align*}
where $(P_1(\cdot),P_2(\cdot))$ is the unique solution of the following Riccati equations on $[t,T]$:
\begin{align}
\label{eq:Riccati}
    \begin{cases}
        \dot P_1(s)=\hA^{\top}P_1(s)+P_1(s)\hA+\hC^{\top}P_2(s)\hC+M_1\\
        \qquad-[P_1(s)\hB+\hC^{\top}P_2(s)\hD][N_1+\hD^{\top}P_2(s)\hD]^{-1}[\hB^{\top}P_1(s)+\hD^{\top}P_2(s)\hC],\\
        \dot P_2(s)=A^{\top}P_2(s)+P_2(s)A+C^{\top}P_2(s)C+M_2\\
        \qquad-[P_2(s)B+C^{\top}P_2(s)D][N_2+D^{\top}P_2(s)D]^{-1}[B^{\top}P_2(s)+D^{\top}P_2(s)C],\\
        P_1(t)=0,\quad P_2(t)=0,\\
        N_1+\hD^{\top}P_2(s)\hD\gg0,\quad N_2+D^{\top}P_2(s)D\gg0.
    \end{cases}
\end{align}
For any $t<T_1\leq T_2$ and $v\in L_{\dbF}^2(t,T_2;\dbR^m)$, the nonnegativity of the running cost implies that 
\begin{align*}
    J_{T_2}(t,\eta;v)\geq J_{T_1}(t,\eta;v|_{[t,T_1]})\geq V_{T_1}(t,\eta).
\end{align*}
Taking the infimum over $v\in L_{\dbF}^2(t,T_2;\dbR^m)$, we obtain $V_{T_2}(t,\eta)\geq V_{T_1}(t,\eta)$.
On the other hand, for every $T>t$,
\begin{align*}
    V_T(t,\eta)\leq J_T(t,\eta;u|_{[t,T]})\leq J(t,\eta;u)<\infty.
\end{align*}
Consequently, $V_T(t,\eta)$ is nondecreasing and bounded with respect to $T$. 
Hence $\lim_{T\to\infty}V_T(t,\eta)$ exists for every $\eta\in L_{\sF_t}^2(\Omega;\dbR^n)$.
For any $x\in\dbR^n$, we have $V_T(t,x)=\lan P_1(T)x,x\ran$ and $V_T(t,\frac{W(t)}{\sqrt{t}}x)=\lan P_2(T)x,x\ran$.
It follows that $P_1(T)$ and $P_2(T)$ are nondecreasing and bounded with respect to $T$.
Hence, there exist $P_1,P_2\in\dbS^n$ such that 
\begin{align*}
    \lim_{T\to\infty}P_1(T)=P_1,\quad\lim_{T\to\infty}P_2(T)=P_2.
\end{align*}
Fix some $T_0>t$.
Since all the weighting matrices are positive definite, $V_{T_0}(t,\eta)>0$ for every nonzero $\eta$.
Thus $P_i\geq P_i(T_0)>0$ for $i=1,2$.
Since $P_2(s)\geq0$ for all $s\geq t$ and $N_1,N_2\in\dbS_+^m$, there exists $\delta>0$ such that
\begin{align*}
    N_1+\hD^{\top}P_2(s)\hD\geq\delta I,\quad N_2+D^{\top}P_2(s)D\geq\delta I,\quad\forall s\geq t.
\end{align*}
Denote 
\begin{align*}
\begin{cases}
    \cR_1(P_1,P_2)\triangleq(\hA^{\top}P_1+P_1\hA+\hC^{\top}P_2\hC+M_1)\\
    \qquad\qquad\quad-(P_1\hB+\hC^{\top} P_2\hD)(N_1+\hD^{\top}P_2\hD)^{-1}(\hB^{\top}P_1+\hD^{\top}P_2\hC),\\
    \cR_2(P_2)\triangleq(A^{\top}P_2+P_2A+C^{\top}P_2C+M_2)\\
    \qquad\qquad-(P_2B+C^{\top}P_2D)(N_2+D^{\top}P_2D)^{-1}(B^{\top}P_2+D^{\top}P_2C).
\end{cases}
\end{align*}
Then 
\begin{align*}
    \cR_1(P_1,P_2)=\lim_{T\to\infty}\cR_1(P_1(T),P_2(T)),\quad\cR_2(P_2)=\lim_{T\to\infty}\cR_2(P_2(T))
\end{align*}
By \eqref{eq:Riccati}, for any $T>t$, we have
\begin{align*}
    |\cR_1(P_1,P_2)|&=\left|\int_T^{T+1}\cR_1(P_1(s),P_2(s))ds+\int_T^{T+1}[\cR_1(P_1,P_2)-\cR_1(P_1(s),P_2(s))]ds\right|\\
    &\leq|P_1(T+1)-P_1(T)|+\int_T^{T+1}|\cR_1(P_1,P_2)-\cR_1(P_1(s),P_2(s))|ds
\end{align*}
and
\begin{align*}
    |\cR_2(P_2)|&=\left|\int_T^{T+1}\cR_2(P_2(s))ds+\int_T^{T+1}[\cR_2(P_2)-\cR_2(P_2(s))]ds\right|\\
    &\leq|P_2(T+1)-P_2(T)|+\int_T^{T+1}|\cR_2(P_2)-\cR_2(P_2(s))|ds.
\end{align*}
Taking $T\to\infty$ in the above two inequalities, we get $\cR_1(P_1,P_2)=0$ and $\cR_2(P_2)=0$.
This proves that $(P_1,P_2)$ solves \eqref{eq:algebraic-Riccati}.
Since $M_1,M_2,N_1,N_2$ were arbitrary, (iii) follows.
    
    (iii) $\implies$ (i).
    Suppose that there exist $M_1,M_2\in\dbS_+^n$ and $N_1,N_2\in\dbS_+^m$ such that \eqref{eq:algebraic-Riccati} admits a solution $P_1,P_2\in\dbS_+^n$.
    Let $(\Theta_1,\Theta_2)$ be defined by 
    \begin{align}
    \label{eq:stabilizer}
\begin{cases}
    \Theta_1\triangleq-(N_1+\hD^{\top}P_2\hD)^{-1}(\hB^{\top}P_1+\hD^{\top}P_2\hC),\\
    \Theta_2\triangleq-(N_2+D^{\top}P_2D)^{-1}(B^{\top}P_2+D^{\top}P_2C).
\end{cases}
\end{align}
Then 
\begin{align*}
\begin{cases}
    \quad\Theta_1^{\top}(N_1+\hD^{\top}P_2\hD)\Theta_1+\Theta_1^{\top}(\hB^{\top}P_1+\hD^{\top}P_2\hC)+(P_1\hB+\hC^{\top}P_2\hD)\Theta_1\\
    =-(P_1\hB+\hC^{\top}P_2\hD)(N_1+\hD^{\top}P_2\hD)^{-1}(\hB^{\top}P_1+\hD^{\top}P_2\hC),\\
    \quad\Theta_2^{\top}(N_2+D^{\top}P_2D)\Theta_2+\Theta_2^{\top}(B^{\top}P_2+D^{\top}P_2C)+(P_2B+C^{\top}P_2D)\Theta_2\\
    =-(P_2B+C^{\top}P_2D)(N_2+D^{\top}P_2D)^{-1}(B^{\top}P_2+D^{\top}P_2C).
\end{cases}
\end{align*}
Hence, $P_1,P_2$ satisfy
\begin{align*}
    \begin{cases}
        \hA_{\Theta_1}^{\top}P_1+P_1\hA_{\Theta_1}+\hC_{\Theta_1}^{\top}P_2\hC_{\Theta_1}+M_1+\Theta_1^{\top}N_1\Theta_1=0,\\
        A_{\Theta_2}^{\top}P_2+P_2A_{\Theta_2}+C_{\Theta_2}^{\top}P_2C_{\Theta_2}+M_2+\Theta_2^{\top}N_2\Theta_2=0.
    \end{cases}
\end{align*}
Since $M_i+\Theta_i^{\top}N_i\Theta_i>0$ for $i=1,2$, \autoref{thm:stability-operator} (viii) implies that system $[A_{\Theta_2},\hA_{\Theta_1}-A_{\Theta_2},C_{\Theta_2},\hC_{\Theta_1}-C_{\Theta_2}]$ is $L^2$-stable at $t$.
Hence, $(\Theta_1,\Theta_2)\in\sS_t$, and system $[A,\bA,C,\bC;B,\bB,D,\bD]$ is $L^2$-stabilizable at $t$.

Now we have proved the equivalence among (i), (ii), and (iii).
It remains to prove the equivalence between (i) and (iv).
By \autoref{prop:stabilizable-t>0}, system $[A,\bA,C,-C;B,\bB,D,-D]$ is $L^2$-stabilizable at $t$ if and only if system $[A,\bA,C,\bC;B,\bB,D,\bD]$ is $L^2$-stabilizable at $t$.
Applying the equivalence between (i) and (iii) to the former system, we obtain the equivalence between (i) and (iv).

By the same argument as in (iii) $\implies$ (i), $(\Theta_1,\Theta_2)$ defined by \eqref{eq:stabilizer-hA-hB}-\eqref{eq:stabilizer-A-B-C-D} is a stabilizer of system $[A,\bA,C,-C;B,\bB,D,-D]$.
By \autoref{prop:stabilizable-t>0}, $(\Theta_1,\Theta_2)$ is also a stabilizer of system $[A,\bA,C,\bC;B,\bB,D,\bD]$ for any $\bC\in\dbR^{n\times n}$ and $\bD\in\dbR^{n\times m}$.
This completes the proof.
\end{proof}

We next consider the non-mean-field system $[A,0,C,0;B,0,D,0]$, namely,
\begin{align}
\label{eq:A-B-C-D}
    \begin{cases}
        dX(s)=[AX(s)+Bu(s)]ds+[CX(s)+Du(s)]dW(s),\quad s\geq t,\\
        X(t)=\eta.
    \end{cases}
\end{align}
We denote system \eqref{eq:A-B-C-D} by $[A,C;B,D]$ and its special case $[A,0;B,0]$ by $[A;B]$.
We say system $[A,C;B,D]$ is $L^2$-stabilizable at $t$ if there exists $F\in\dbR^{m\times n}$ such that system $[A+BF,C+DF]$ is $L^2$-stable at $t$; see \cite{Sun-Yong2020}.
Any such $F$ is called a stabilizer of system $[A,C;B,D]$ at $t$.
We denote the sets of stabilizers at $t$ for systems $[A,C;B,D]$ and $[A;B]$ by $\sS_t[A,C;B,D]$ and $\sS_t[A;B]$, respectively.
The following proposition characterizes the $L^2$-stabilizability of these two systems at any initial time $t\geq0$.

\begin{proposition}
\label{prop:stabilizable-SDE}
    Let $t\geq0$.
    Then system $[A,C;B,D]$ is $L^2$-stabilizable at $t$ if and only if, for any (equivalently, some) $M_2\in\dbS_+^n$ and $N_2\in\dbS_+^m$, the algebraic Riccati equation \eqref{eq:Riccati-A-B-C-D} admits a solution $P_2\in\dbS_+^n$.
    In this case, $\sS_t[A,C;B,D]$ is independent of $t$ and 
    \begin{align}
    \label{eq:stabilizer-SDE}
        F_2\triangleq-(N_2+D^{\top}P_2D)^{-1}(B^{\top}P_2+D^{\top}P_2C)\in\sS_t[A,C;B,D].
    \end{align}
    Consequently, system $[A;B]$ is $L^2$-stabilizable at $t$ if and only if, for any (equivalently, some) $M_1\in\dbS_+^n$ and $N_1\in\dbS_+^m$, the algebraic Riccati equation 
        \begin{align*}
             A^{\top}P_1+P_1A+M_1-P_1B N_1^{-1}B^{\top}P_1=0
        \end{align*}
        admits a solution $P_1\in\dbS_+^n$.
        In this case, $\sS_t[A;B]$ is independent of $t$ and
        \begin{align}
        \label{eq:stabilizer-ODE}
           F_1\triangleq-N_1^{-1}B^{\top}P_1\in\sS_t[A;B].
        \end{align}
\end{proposition}

\begin{proof}
    By \autoref{prop:SDE-stable}, for each fixed $F\in\dbR^{m\times n}$, the $L^2$-stability of system $[A+BF,C+DF]$ is independent of the initial time $t$.
    Hence $\sS_t[A,C;B,D]=\sS_0[A,C;B,D]$ for every $t\geq0$.
    By \cite[Theorem 3.3.5]{Sun-Yong2020}, the first assertion holds.
    The second assertion follows by taking $C=0$ and $D=0$.
This completes the proof.
\end{proof}

In view of \autoref{prop:stabilizable-SDE}, we omit the initial time when discussing the $L^2$-stabilizability of $[A;B]$ and $[A,C;B,D]$ and write $\sS[A;B]$ and $\sS[A,C;B,D]$ for their respective sets of stabilizers.
We now return to the mean-field system and characterize its stabilizers at positive initial times.

\begin{theorem}
\label{thm:stabilizable-two-system}
    Let $t>0$.
    Then $\sS_t=\sS[\hA;\hB]\times\sS[A,C;B,D]$.
    Consequently, system $[A,\bA,C,\bC;B,\bB,D,\bD]$ is $L^2$-stabilizable at $t$ if and only if system $[\hA;\hB]$ and system $[A,C;B,D]$ are both $L^2$-stabilizable.
\end{theorem}

\begin{proof}
    By the definition of $\sS_t$ and \autoref{prop:stable-t>0-independent-bC}, $(\Theta_1,\Theta_2)\in\sS_t$ if and only if $\hA+\hB\Theta_1$ is stable and system $[A+B\Theta_2,C+D\Theta_2]$ is $L^2$-stable.
    By definition, these two conditions are equivalent to $\Theta_1\in\sS[\hA;\hB]$ and $\Theta_2\in\sS[A,C;B,D]$, respectively.
    This completes the proof.
\end{proof}

\subsection{Stabilizability at zero initial time}

We now turn to the $L^2$-stabilizability of system $[A,\bA,C,\bC;B,\bB,D,\bD]$ at $t=0$.
For a deterministic initial state $x\in\dbR^n$, system \eqref{eq:system} takes the form
\begin{align}
\label{eq:system-t=0}
    \begin{cases}
        dX(s)=[AX(s)+\bA\dbE X(s)+Bu(s)+\bB\dbE u(s)]ds\\
        \qquad\qquad+[CX(s)+\bC\dbE X(s)+Du(s)+\bD\dbE u(s)]dW(s),\quad s\geq0,\\
        X(0)=x\in\dbR^n.
    \end{cases}
\end{align}
We write $X(\cdot;x,u)$ for the solution of \eqref{eq:system-t=0}.
The following matrix lemma will be used in the analysis.

\begin{lemma}
\label{lem:Moore-Penrose}
    Suppose that the block matrix 
    $\begin{pmatrix}
            M&N\\
            N^{\top}&R
        \end{pmatrix}$
    is positive semidefinite, where $M,N,R$ are real matrices with compatible dimensions.
    Then $N^{\top}=N^{\top}M^{\dagger}M$ and $R-N^{\top}M^{\dagger}N\geq0$.
\end{lemma}

\begin{proof}
    For any $v\in\ker M$, we have
    \begin{align*}
        \begin{pmatrix}
            v^{\top}&0
        \end{pmatrix}
        \begin{pmatrix}
            M&N\\N^{\top}&R
        \end{pmatrix}
        \begin{pmatrix}
            v\\0
        \end{pmatrix}
        =v^{\top}Mv=0,
    \end{align*}
    which implies that 
    \begin{align*}
        \begin{pmatrix}
            Mv\\N^{\top}v
        \end{pmatrix}
        =
        \begin{pmatrix}
            M&N\\N^{\top}&R
        \end{pmatrix}
        \begin{pmatrix}
            v\\0
        \end{pmatrix}
        =0.
    \end{align*}
    Hence, $v\in\ker N^{\top}$ and then $\ker M\subset\ker N^{\top}$.
    Since $M(I-M^{\dagger}M)=0$, we have $N^{\top}(I-M^{\dagger}M)=0$, namely, $N^{\top}=N^{\top}M^{\dagger}M$.
    Moreover,
    \begin{align*}
        R-N^{\top}M^{\dagger}N=
        \begin{pmatrix}
            -M^{\dagger}N\\I
        \end{pmatrix}^{\top}
        \begin{pmatrix}
            M&N\\N^{\top}&R
        \end{pmatrix}
        \begin{pmatrix}
            -M^{\dagger}N\\I
        \end{pmatrix}
        \geq0.
    \end{align*}
    This completes the proof.
\end{proof}

The following theorem establishes the equivalence of open-loop and closed-loop $L^2$-stabilizability for system $[A,\bA,C,\bC;B,\bB,D,\bD]$ at $t=0$ and characterizes this property in terms of matrix inequalities.

\begin{theorem}
\label{thm:stabilizable-t=0}
    The following statements are equivalent.
    \begin{enumerate}[(i)]
        \item System $[A,\bA,C,\bC;B,\bB,D,\bD]$ is $L^2$-stabilizable at $t=0$.
        \item There exist $\Theta_1,\Theta_2\in\dbR^{m\times n}$, $Q_1\in\dbS_+^n$, and $Q_2\in\bar\dbS_+^n$ such that
    \begin{align*}
    \begin{cases}
       \hA_{\Theta_1}Q_1+Q_1\hA_{\Theta_1}^{\top}<0,\\
       A_{\Theta_2}Q_2+Q_2A_{\Theta_2}^{\top}+C_{\Theta_2}Q_2C_{\Theta_2}^{\top}+\hC_{\Theta_1}Q_1\hC_{\Theta_1}^{\top}\leq0.
    \end{cases}
    \end{align*}
    \item $\cU(0,x)\neq\emptyset$ for any $x\in\dbR^n$.
    \end{enumerate}
    Moreover, $(\Theta_1,\Theta_2)\in\sS_0$ if and only if $\hA_{\Theta_1}$ is stable and $\im(\hC_{\Theta_1})\subset\cD[A_{\Theta_2},C_{\Theta_2}]$.
\end{theorem}

\begin{proof}
    (i) $\iff$ (ii).
    It follows directly from \autoref{thm:stable-t=0} (i)-(ii) and the definition of $L^2$-stabilizability.
   
    (i) $\implies$ (iii).
    Suppose that $\Theta\triangleq(\Theta_1,\Theta_2)\in\sS_0$.
    Then for any $x\in\dbR^n$, the solution $X_{\Theta}(\cdot)$ of 
     \begin{align*}
        \begin{cases}
            dX_{\Theta}=[A_{\Theta_2}X_{\Theta}+(\hA_{\Theta_1}-A_{\Theta_2})\dbE X_{\Theta}]ds+[C_{\Theta_2}X_{\Theta}+(\hC_{\Theta_1}-C_{\Theta_2})\dbE X_{\Theta}]dW,\\
            X_{\Theta}(0)=x,
        \end{cases}
    \end{align*}
    belongs to $\cX[0,\infty)$.
    Let $u=\Theta_1\dbE X_{\Theta}+\Theta_2(X_{\Theta}-\dbE X_{\Theta})\in L_{\dbF}^2(0,\infty;\dbR^m)$.
    By uniqueness of the solution, $X(\cdot;x,u)=X_{\Theta}(\cdot)$.
    Thus $u(\cdot)\in\cU(0,x)$.
    Since $x$ is arbitrary, (iii) follows.

    (iii) $\implies$ (ii).
Let $e_1,\cdots,e_n$ be the standard basis of $\dbR^n$.
For each $i=1,\cdots,n$, choose $u_i\in\cU(0,e_i)$ and set $X_i(\cdot)=X(\cdot;e_i,u_i)$.
Define
\begin{align*}
    \begin{cases}
       m_i=\dbE X_i,\quad z_i=X_i-m_i,\quad\bar u_i=\dbE u_i,\quad v_i=u_i-\bar u_i,\\
    M=(m_1,\cdots,m_n),\quad Z=(z_1,\cdots,z_n),\quad
        U=(\bar u_1,\cdots,\bar u_n),\quad V=(v_1,\cdots,v_n). 
    \end{cases}
\end{align*}
Then $M(\cdot)$ and $Z(\cdot)$ satisfy 
\begin{align*}
    \begin{cases}
        \dot M=\hA M+\hB U,\quad M(0)=I,\\
        dZ=(AZ+BV)ds+(CZ+DV+\hC M+\hD U)dW(s),\quad Z(0)=0.
    \end{cases}
\end{align*}
Since $u_i$ and $X_i$ are square-integrable for all $1\leq i\leq n$, so are $M,U,Z$, and $V$.
Define
\begin{align*}
        &\Sigma_1=\begin{pmatrix}
        Q_1&\G_1^{\top}\\
        \G_1&R_1
    \end{pmatrix}
    \triangleq\int_0^{\infty}
    \begin{pmatrix}
        M(s)\\U(s)
    \end{pmatrix}
    \begin{pmatrix}
        M(s)^{\top}&U(s)^{\top}
    \end{pmatrix}
    ds,\\
    &\Sigma_2=\begin{pmatrix}
        Q_2&\G_2^{\top}\\
        \G_2&R_2
    \end{pmatrix}
    \triangleq\int_0^{\infty}\dbE\left[
    \begin{pmatrix}
        Z(s)\\V(s)
    \end{pmatrix}
    \begin{pmatrix}
        Z(s)^{\top}&V(s)^{\top}
    \end{pmatrix}
    \right]ds.
\end{align*}
Clearly, $\Sigma_1,\Sigma_2\geq0$ and $Q_2\in\bar\dbS_+^n$.
Moreover, the continuity of $M(\cdot)$, together with $M(0)=I$, implies that $Q_1\in\dbS_+^n$.
\autoref{lem:Moore-Penrose} yields
\begin{align*}
    \G_2=\G_2Q_2^{\dagger}Q_2,\quad \Delta_1\triangleq R_1-\G_1Q_1^{-1}\G_1^{\top}\geq0,\quad\Delta_2\triangleq R_2-\G_2Q_2^{\dagger}\G_2^{\top}\geq0.
\end{align*}
Noting that $\dbE Z(\cdot)\equiv0$ and $\dbE V(\cdot)\equiv0$, Itô's formula yields
\begin{equation}
\label{eq:stabilizable-t=0-Ito}
\begin{aligned}
\frac{d}{ds}(MM^{\top})
=&\hA MM^{\top}+MM^{\top}\hA^{\top}
   +\hB UM^{\top}+MU^{\top}\hB^{\top},\\
\frac{d}{ds}\dbE(ZZ^{\top})
=&A\dbE(ZZ^{\top})+\dbE(ZZ^{\top})A^{\top}\quad+B\dbE(VZ^{\top})+\dbE(ZV^{\top})B^{\top}\\
+(C\;D)&\dbE\left[
 \begin{pmatrix}
 Z\\ V
 \end{pmatrix}
 \begin{pmatrix}
 Z^{\top}&V^{\top}
 \end{pmatrix}
 \right](C\;D)^{\top}+(\hC\;\hD)
 \begin{pmatrix}
 M\\ U
 \end{pmatrix}
 \begin{pmatrix}
 M^{\top}&U^{\top}
 \end{pmatrix}
 (\hC\;\hD)^{\top}.
\end{aligned}
\end{equation}
Since $M,U,Z$, and $V$ are square-integrable, \eqref{eq:stabilizable-t=0-Ito} implies that $MM^{\top}$, $\dbE(ZZ^{\top})$, and their derivatives are integrable on $(0,\infty)$.
Hence,
\begin{align*}
    \lim_{s\to\infty}M(s)M(s)^{\top}=0,\quad\lim_{s\to\infty}\dbE[Z(s)Z(s)^{\top}]=0.
\end{align*}
Let $\Theta_1=\G_1Q_1^{-1}$ and $\Theta_2=\G_2Q_2^{\dagger}$.
Integrating the two equations in \eqref{eq:stabilizable-t=0-Ito} over $[0,\infty)$, we obtain 
\begin{align*}
    &\hA_{\Theta_1}Q_1+Q_1\hA_{\Theta_1}^{\top}=\hA Q_1+Q_1\hA^{\top}+\hB\G_1+\G_1^{\top}\hB^{\top}=\int_0^{\infty}\frac{d}{ds}[M(s)M(s)^{\top}]ds=-I<0,\\
    &A_{\Theta_2}Q_2+Q_2A_{\Theta_2}^{\top}+C_{\Theta_2}Q_2C_{\Theta_2}^{\top}+\hC_{\Theta_1}Q_1\hC_{\Theta_1}^{\top}+D\Delta_2D^{\top}+\hD\Delta_1\hD^{\top}\\
    &=AQ_2+Q_2A^{\top}+B\G_2+\G_2^{\top}B^{\top}+(C\;D)\Sigma_2(C\;D)^{\top}+(\hC\;\hD)\Sigma_1(\hC\;\hD)^{\top}\\
    &=\int_0^{\infty}\frac{d}{ds}\dbE[Z(s)Z(s)^{\top}]ds=0
\end{align*}
Since $\Delta_1,\Delta_2\geq0$, we obtain
\begin{align*}
   A_{\Theta_2}Q_2+Q_2A_{\Theta_2}^{\top}+C_{\Theta_2}Q_2C_{\Theta_2}^{\top}+\hC_{\Theta_1}Q_1\hC_{\Theta_1}^{\top}\leq0.
\end{align*}
This proves (ii).
The final assertion follows from \autoref{thm:stable-t=0} (iv).
This completes the proof.
\end{proof}

Combining \autoref{thm:stabilizability-Riccati} and \autoref{thm:stabilizable-t=0}, we conclude that, for every $t\geq0$, system $[A,\bA,C,\bC;B,\bB,D,\bD]$ is open-loop $L^2$-stabilizable at $t$ if and only if it is closed-loop $L^2$-stabilizable at $t$.
We next study the admissible controls for the nonhomogeneous system \eqref{eq:MF-SDE-nonhomogeneous}.
Let $X(\cdot;t,\eta,u,b,\sigma)$ denote the solution of \eqref{eq:MF-SDE-nonhomogeneous}.
For fixed $\eta\in L_{\sF_t}^2(\Omega;\dbR^n)$ and $b,\sigma\in L_{\dbF}^2(t,\infty;\dbR^n)$, define the set of admissible controls of \eqref{eq:MF-SDE-nonhomogeneous} by
\begin{align*}
    \cU(t,\eta;b,\sigma)=\{u(\cdot)\in L_{\dbF}^2(t,\infty;\dbR^m):X(\cdot;t,\eta,u,b,\sigma)\in\cX[t,\infty)\}.
\end{align*}
The following theorem gives a characterization of $\cU(t,\eta;b,\sigma)$.

\begin{theorem}
\label{thm:stabilizable-nonhomogeneous}
    Let $t\geq0$.
    Consider the following statements:
    \begin{enumerate}[(i)]
        \item For any $\eta\in L_{\sF_t}^2(\Omega;\dbR^n)$ and $b,\sigma\in L_{\dbF}^2(t,\infty;\dbR^n)$, $\cU(t,\eta;b,\sigma)\neq\emptyset$.
        \item There exists $\Theta=(\Theta_1,\Theta_2)\in\dbR^{m\times n}\times\dbR^{m\times n}$ such that, for any $\eta\in L_{\sF_t}^2(\Omega;\dbR^n)$ and $b,\sigma\in L_{\dbF}^2(t,\infty;\dbR^n)$, the set of admissible controls is given by
    \begin{align}
    \label{eq:admissible-control}
        \cU(t,\eta;b,\sigma)=\{\Theta_1\dbE X_{\Theta}^v+\Theta_2(X_{\Theta}^v-\dbE X_{\Theta}^v)+v:v\in L_{\dbF}^2(t,\infty;\dbR^m)\},
    \end{align}
  where $X_{\Theta}^v(\cdot)$ solves the following MF-SDE
    \begin{align}
    \label{eq:closed-loop}
    \begin{cases}
        dX_{\Theta}^v=[A_{\Theta_2}X_{\Theta}^v+(\hA_{\Theta_1}-A_{\Theta_2})\dbE X_{\Theta}^v+Bv+\bB\dbE v+b]ds\\
        \qquad\quad+[C_{\Theta_2}X_{\Theta}^v+(\hC_{\Theta_1}-C_{\Theta_2})\dbE X_{\Theta}^v+Dv+\bD\dbE v+\sigma]dW(s),\\
        X_{\Theta}^v(t)=\eta.
    \end{cases}
    \end{align}
        \item $\sS[\hA;\hB]\times\sS[A,C;B,D]\neq\emptyset$.
    \end{enumerate}
    If $t>0$, statements (i)-(iii) are equivalent.
    If $t=0$, statements (ii) and (iii) are equivalent, and each implies (i).
\end{theorem}

\begin{proof}
    (iii) $\implies$ (ii).
    Suppose that $(\Theta_1,\Theta_2)\in\sS[\hA;\hB]\times\sS[A,C;B,D]$.
    Then $\hA+\hB\Theta_1$ is stable and system $[A+B\Theta_2,C+D\Theta_2]$ is $L^2$-stable.
    Fix any $\eta\in L_{\sF_t}^2(\Omega;\dbR^n)$ and $b,\sigma\in L_{\dbF}^2(t,\infty;\dbR^n)$.
    For any $v\in L_{\dbF}^2(t,\infty;\dbR^m)$, let $X_{\Theta}^v(\cdot)$ be the solution of \eqref{eq:closed-loop}.
    By \autoref{thm:stable-nonhomogeneous}, the solution $X_{\Theta}^v(\cdot)\in\cX[t,\infty)$.
    Hence $u\triangleq\Theta_1\dbE X_{\Theta}^v+\Theta_2(X_{\Theta}^v-\dbE X_{\Theta}^v)+v\in L_{\dbF}^2(t,\infty;\dbR^m)$.
    Since $X(\cdot;t,\eta,u,b,\sigma)$ also satisfies \eqref{eq:closed-loop}, we have $X(\cdot;t,\eta,u,b,\sigma)=X_{\Theta}^v(\cdot)\in\cX[t,\infty)$.
    Thus $u(\cdot)\in\cU(t,\eta;b,\sigma)$.
    For the reverse inclusion, take any $u\in\cU(t,\eta;b,\sigma)$ and let $X(\cdot)\triangleq X(\cdot;t,\eta,u,b,\sigma)\in\cX[t,\infty)$.
    Set $v\triangleq u-\Theta_1\dbE X-\Theta_2(X-\dbE X)\in L_{\dbF}^2(t,\infty;\dbR^m)$.
    Since $X_{\Theta}^v(\cdot)$ satisfies \eqref{eq:MF-SDE-nonhomogeneous}, we have $X_{\Theta}^v(\cdot)=X(\cdot)\in\cX[t,\infty)$.
    Hence $u=\Theta_1\dbE X_{\Theta}^v+\Theta_2(X_{\Theta}^v-\dbE X_{\Theta}^v)+v$.
    This proves (ii).

    (ii) $\implies$ (i) + (iii).
    Choose a pair $\Theta=(\Theta_1,\Theta_2)$ for which \eqref{eq:admissible-control} holds for all $\eta,b,\sigma$.
    Then $u\triangleq\Theta_1\dbE X_{\Theta}^0+\Theta_2(X_{\Theta}^0-\dbE X_{\Theta}^0)\in\cU(t,\eta;b,\sigma)$ and (i) holds.
    Since $X(\cdot;t,\eta,u,b,\sigma)$ and $X_{\Theta}^0(\cdot)$  satisfy the same system, we have $X_{\Theta}^0(\cdot)=X(\cdot;t,\eta,u,b,\sigma)\in\cX[t,\infty)$.
    Since $\eta,b,\sigma$ are arbitrary, \autoref{thm:stable-nonhomogeneous} yields that $\hA+\hB\Theta_1$ is stable and system $[A+B\Theta_2,C+D\Theta_2]$ is $L^2$-stable.
    Consequently, $(\Theta_1,\Theta_2)\in\sS[\hA;\hB]\times\sS[A,C;B,D]$.
    This proves (iii).

    (i) $\implies$ (iii) for $t>0$.
    Taking $b=\sigma=0$, we obtain $\cU(t,\eta)\neq\emptyset$ for any $\eta\in L_{\sF_t}^2(\Omega;\dbR^n)$.
    By \autoref{thm:stabilizability-Riccati} and \autoref{thm:stabilizable-two-system}, (iii) holds.
    This completes the proof.
\end{proof}

At $t=0$, condition (iii) of \autoref{thm:stabilizable-nonhomogeneous} implies (i).
The following example shows that the converse does not hold in general.

\begin{example}
    Consider the scalar system $[1,-2,0,0;0,0,1,0]$. 
    For any $x\in\dbR$ and $b,\sigma\in L_{\dbF}^2(0,\infty;\dbR)$, the corresponding nonhomogeneous system is
    \begin{align*}
        dX(s)=[X(s)-2\dbE X(s)+b(s)]ds+[u(s)+\sigma(s)]dW(s),\quad X(0)=x.
    \end{align*}
    Let $m(\cdot)\triangleq\dbE X(\cdot)$ and $Y(\cdot)\triangleq X(\cdot)-\dbE X(\cdot)$.
    Then $m(\cdot)$ and $Y(\cdot)$ satisfy
    \begin{align*}
        &\dot m(s)=-m(s)+\dbE b(s),\q m(0)=x,\\
        &dY(s)=[Y(s)+b(s)-\dbE b(s)]ds+[u(s)+\sigma(s)]dW(s),\quad Y(0)=0.
    \end{align*}
    Then $m(\cdot)\in L_{\dbF}^2(0,\infty;\dbR)$ by \autoref{thm:stable-nonhomogeneous}.
    Consider the following BSDE over $[0,\infty)$:
    \begin{align*}
        dV(s)=[V(s)+b(s)-\dbE b(s)]ds+Z(s)dW(s),\quad s\geq0.
    \end{align*}
    By \cite[Theorem 3.3]{sun2016}, the above BSDE admits a unique solution $(V(\cdot),Z(\cdot))\in\cX[0,\infty)\times L_{\dbF}^2(0,\infty;\dbR)$.
    Taking expectations gives $\dbE V(s)=e^sV(0)$.
    Since $V(\cdot)\in\cX[0,\infty)$, this forces $V(0)=0$ almost surely.
    Set $u=Z-\sigma$.
    Then $Y(\cdot)$ and $V(\cdot)$ satisfy the same SDE with the same initial value, so $Y=V$.
    Since $u$ is square-integrable and $X=m+V\in\cX[0,\infty)$, we have $u\in\cU(0,x;b,\sigma)$.
    This proves (i).
On the other hand, $[A,C;B,D]=[1,0;0,1]$.
    For any constant feedback $F$, the corresponding closed-loop equation is
    \begin{align*}
        dH(s) = H(s) ds + FH(s) dW(s)
    \end{align*}
Taking $H(0)=1$ gives $\dbE|H(s)|^2=e^{(2+F^2)s}$.
Hence $\sS[1, 0; 0, 1] = \emptyset$, so (iii) fails.
\end{example}

For any $t>0$, \autoref{thm:stabilizable-two-system} and \autoref{thm:stabilizable-nonhomogeneous} show that $L^2$-stabilizability of system \eqref{eq:system} at $t$ implies condition (i) of \autoref{thm:stabilizable-nonhomogeneous}. 
The following example shows that this implication can fail at $t=0$.

\begin{example}
    Consider the scalar system $[1,-2,0,0;0,1,0,0]$.
    Since system $[1,-2,0,0]$ is $L^2$-stable at $t=0$, $(0,0)\in\sS_0$.
     On the other hand, let $X(\cdot)$ be the solution of the following nonhomogeneous system with $\eta=0$, $b=0$, and $\sigma=1_{[0,1]}$:
    \begin{align}
    \label{eq:example-nonhomogeneous}
    \begin{cases}
        dX(s)=[X(s)-2\dbE X(s)+\dbE u(s)]ds+1_{[0,1]}(s)dW(s),\\
        X(0)=0.
    \end{cases}
    \end{align}
    Hence, $Z(\cdot)\triangleq X(\cdot)-\dbE X(\cdot)$ satisfies
    \begin{align*}
         dZ(s)=Z(s)ds+1_{[0,1]}(s)dW(s),\quad Z(0)=0.
    \end{align*}
    The calculation in \autoref{example:stable-nonhomogeneous} gives
    \begin{align*}
    \dbE|X(s)|^2\geq\dbE|Z(s)|^2=\frac{e^2-1}{2}e^{2(s-1)},\quad\forall s\geq1.   
    \end{align*}
   Thus $X(\cdot)\notin\cX[0,\infty)$ for every $u\in L_{\dbF}^2(0,\infty;\dbR)$.
    Consequently, $\cU(0,0;0,1_{[0,1]})=\emptyset$, and condition (i) fails.
\end{example}

\subsection{Spectral criteria}
\label{sec:backward-system}

In this subsection, we derive spectral criteria for $L^2$-stabilizability at both positive and zero initial times.
We recall the notion of the maximal stabilizable subspace introduced in \cite{zuo2026}.
Let $Y(\cdot;x,u)$ denote the solution of system \eqref{eq:A-B-C-D} with $t=0$ and $\eta=x\in\dbR^n$.
Define
\begin{align*}
    \sE\equiv\sE[A,C;B,D]=\{x\in\dbR^n:\exists u(\cdot)\in L_{\dbF}^2(0,\infty;\dbR^m)\text{ such that }Y(\cdot;x,u)\in\cX[0,\infty)\}.
\end{align*}
Sun et al. \cite{zuo2026} developed two methods for computing $\sE$, based on dimension reduction and semidefinite programming, respectively.

\begin{theorem}
\label{thm:spectral-criteria}
    Let $R$ be the orthogonal projection matrix onto $\sE^{\perp}$ and set
\begin{align}
\label{eq:MGFN}
    M=R\hD,\quad G=R\hC,\quad F=-M^{\dagger}G,\quad N=I-M^{\dagger}M.
\end{align}
    \begin{enumerate}[(i)]
        \item System \eqref{eq:system} is $L^2$-stabilizable at $t>0$ if and only if 
        \begin{align*}
            \sE=\dbR^n\qquad\text{ and }\qquad\rank(\lambda I-\hA,\hB)=n,\quad\forall\lambda\in\bar\dbC_+.
        \end{align*}
        \item System \eqref{eq:system} is $L^2$-stabilizable at $t=0$ if and only if 
        \begin{align*}
            \rank(M,G)=\rank M\qquad\text{ and }\qquad\rank(\lambda I-\hA-\hB F,\hB N)=n,\quad\forall\lambda\in\bar\dbC_+.
        \end{align*}
    \end{enumerate}
\end{theorem}

\begin{proof}
    (i)
    By \autoref{thm:stabilizable-two-system}, system \eqref{eq:system} is $L^2$-stabilizable at $t>0$ if and only if both systems $[\hA;\hB]$ and $[A,C;B,D]$ are $L^2$-stabilizable.
    By the classical Hautus criterion, system $[\hA;\hB]$ is $L^2$-stabilizable if and only if 
    \begin{align*}
        \rank(\lambda I-\hA,\hB)=n,\quad\forall\lambda\in\bar\dbC_+.
    \end{align*}
    On the other hand, by the definition of $\sE$, system $[A,C;B,D]$ is $L^2$-stabilizable if and only if $\sE=\dbR^n$.
    This proves (i).

    (ii)
    By \cite[Theorem 4.5]{zuo2026}, $\cD[A+B\Theta_2,C+D\Theta_2]\subset\sE$ for any $\Theta_2\in\dbR^{m\times n}$, and there exists $\Theta_2^*\in\dbR^{m\times n}$ such that 
    $\cD[A+B\Theta_2^*,C+D\Theta_2^*]=\sE$.
    It follows from \autoref{thm:stabilizable-t=0} that system \eqref{eq:system} is $L^2$-stabilizable at $t=0$ if and only if there exists $\Theta_1\in\dbR^{m\times n}$ such that $\hA+\hB\Theta_1$ is stable and $\im(\hC+\hD\Theta_1)\subset\sE$.
    Since $\ker R=\sE$, we have 
    \begin{align*}
        \im(\hC+\hD\Theta_1)\subset\sE\iff R(\hC+\hD\Theta_1)=0\iff M\Theta_1=-G.
    \end{align*}
    Clearly, the matrix equation $M\Theta_1=-G$ admits a solution if and only if $\rank(M,G)=\rank M$.
    In this case, all its solutions are given by
    \begin{align*}
        \Theta_1=-M^{\dagger}G+(I-M^{\dagger}M)K=F+NK,\quad K\in\dbR^{m\times n}.
    \end{align*}
    Consequently, system \eqref{eq:system} is $L^2$-stabilizable at $t=0$ if and only if $\rank(M,G)=\rank M$ and the deterministic system $[\hA+\hB F;\hB N]$ is $L^2$-stabilizable.
    By the classical Hautus criterion (see \cite{hespanha2018}), the latter condition is equivalent to 
    \begin{align*}
        \rank(\lambda I-\hA-\hB F,\hB N)=n,\quad\forall\lambda\in\bar\dbC_+.
    \end{align*}
    This completes the proof.
\end{proof}

For backward-structured systems, the spectral criteria in \autoref{thm:spectral-criteria} can be further simplified.
We first show that, when $D$ and $\hD$ both have full row rank, system \eqref{eq:system} can be reduced to a backward-structured system while preserving $L^2$-stabilizability at every initial time $t\geq0$.

\begin{theorem}
\label{thm:full-rank}
    Let $t\geq0$ and suppose that $D$ and $\hD$ both have full row rank.
    Define
    \begin{align*}
        \begin{cases}
            \G=(D^{\dagger},I-D^{\dagger}D),\quad\wh\G=(\hD^{\dagger},I-\hD^{\dagger}\hD),\\
            \BA=A-BD^{\dagger}C,\quad\wh\BA=\hA-\hB\hD^{\dagger}\hC,\\
            \dbB=B\G,\quad\wh\dbB=\hB\wh\G,\quad\dbD=(I,0),\\
            \bar\BA=\wh\BA-\BA,\quad\bar\dbB=\wh\dbB-\dbB.
        \end{cases}
    \end{align*}
    Then system \eqref{eq:system} is $L^2$-stabilizable at $t$ if and only if system $[\BA,\bar\BA,0,0;\dbB,\bar\dbB,\dbD,0]$ is $L^2$-stabilizable at $t$.
    Moreover, if $(\Theta_1,\Theta_2)\in\sS_t$, then $(L_1,L_2)\in\sS_t[\BA,\bar\BA,0,0;\dbB,\bar\dbB,\dbD,0]$, where 
    \begin{align}
    \label{eq:L-transform}
        L_1=((\hC+\hD\Theta_1)^{\top},\Theta_1^{\top})^{\top},\quad L_2=((C+D\Theta_2)^{\top},\Theta_2^{\top})^{\top}.
    \end{align}
    Conversely, if $(L_1,L_2)\in\sS_t[\BA,\bar\BA,0,0;\dbB,\bar\dbB,\dbD,0]$, then $(\Theta_1,\Theta_2)\in\sS_t$, where
    \begin{align}
    \label{eq:Theta-transform}
        \Theta_1=\wh\G L_1-\hD^{\dagger}\hC,\quad\Theta_2=\G L_2-D^{\dagger}C.
    \end{align}
\end{theorem}

\begin{proof}
    Let $L_1,L_2\in\dbR^{(n+m)\times n}$ and define $\Theta_1,\Theta_2$ by \eqref{eq:Theta-transform}.
    Since $D$ and $\hD$ both have full row rank, we have
    \begin{align*}
        DD^{\dagger}=\hD\hD^{\dagger}=I,\quad D\G=\hD\wh\G=\dbD.
    \end{align*}
    It follows that
    \begin{align*}
        \hA+\hB\Theta_1=\wh\BA+\wh\dbB L_1,\quad\hC+\hD\Theta_1=\dbD L_1,\\
        A+B\Theta_2=\BA+\dbB L_2,\quad C+D\Theta_2=\dbD L_2.
    \end{align*}
    Consequently, the two systems have identical closed-loop dynamics under the respective feedback pairs $(\Theta_1,\Theta_2)$ and $(L_1,L_2)$ .
    Hence,
    \begin{align*}
        (\Theta_1,\Theta_2)\in\sS_t\iff(L_1,L_2)\in\sS_t[\BA,\bar\BA,0,0;\dbB,\bar\dbB,\dbD,0].
    \end{align*}
    Conversely, for any $\Theta_1,\Theta_2\in\dbR^{m\times n}$, the matrices $L_1,L_2$ defined by \eqref{eq:L-transform} satisfy \eqref{eq:Theta-transform}.
    This completes the proof.
\end{proof}

In view of \autoref{thm:full-rank}, we now consider the following backward-structured system:
\begin{align}
\label{eq:backward-system}
    \begin{cases}
        dX(s)=[AX(s)+\bA\dbE  X(s)+Bu(s)+\bB\dbE u(s)+Cz(s)+\bC\dbE z(s)]ds+z(s)dW(s),\\
        X(t)=\eta.
    \end{cases}
\end{align}
Here, $u(\cdot)$ and $z(\cdot)$ are controls taking values in $\dbR^m$ and $\dbR^n$, respectively.
For such a system, the condition $\sE=\dbR^n$ in \autoref{thm:spectral-criteria} (i) admits a spectral characterization, while the first rank condition in \autoref{thm:spectral-criteria} (ii) is automatically satisfied.
This leads to the following Hautus-type criteria for $L^2$-stabilizability.

\begin{theorem}
\label{thm:Hautus}
    \begin{enumerate}[(i)]
        \item System \eqref{eq:backward-system} is $L^2$-stabilizable at $t>0$ if and only if both of the following conditions hold:
    \begin{enumerate}[(a)]
        \item $\rank(\lambda I-\hA,\hB,\hC)=n$ for any $\lambda\in\bar\dbC_+$.
        \item $B^{\top}H\neq0$ for any eigenpair $(\lambda,H)\in(-\infty,0]\times\bar\dbS_+^n\setminus\{0\}$ of $\cL_{(-A,C)}^*$, where $\cL_{(-A,C)}^*:\dbS^n\to\dbS^n$ is defined by 
        \begin{align*}
            \cL_{(-A,C)}^*(P)=-PA-A^{\top}P+C^{\top}PC,\quad\forall P\in\dbS^n.
        \end{align*}
    \end{enumerate}
    \item System \eqref{eq:backward-system} is $L^2$-stabilizable at $t=0$ if and only if
    \begin{align}
    \label{eq:Hautus-t=0}
        \rank(\lambda I-\hA,\hB,\hC\bar S)=n,\quad\forall\lambda\in\bar\dbC_+,
    \end{align}
    where $\bar S$ is the largest symmetric solution of the algebraic Riccati equation 
    \begin{align}
\label{eq:algebraic-Riccati-equation-backward}
   -AS-SA^{\top}+CSC^{\top}+BB^{\top}-S^2=0.
\end{align}
    \end{enumerate}
\end{theorem}

\begin{proof}
    Write 
    \begin{align*}
        B_0=(B,C),\quad\bar B_0=(\bar B,\bar C),\quad D_0=(0,I).
    \end{align*}
    Then system \eqref{eq:backward-system} can be written as system $[A,\bA,0,0;B_0,\bar B_0,D_0,0]$.
    Set $\sE_0\equiv\sE[A,0;B_0,D_0]$.
 By \autoref{thm:spectral-criteria} (i), system \eqref{eq:backward-system} is $L^2$-stabilizable at $t>0$ if and only if condition (a) holds and $\sE_0=\dbR^n$.
By \cite[Theorem 4.6]{sun2026}, the latter is equivalent to condition (b).
This proves (i).

We now prove (ii).
Let $R$ be the orthogonal projection onto $\sE_0^{\perp}$.
Using the same notation in \eqref{eq:MGFN}, we have
\begin{align*}
    M=RD_0=(0,R),\quad G=0,\quad F=0.
\end{align*}
Since $R^{\top}=R^2=R$, we obtain
\begin{align*}
    M^{\dagger}=
    \begin{pmatrix}
        0\\R
    \end{pmatrix},\quad
    N=I-M^{\dagger}M=
    \begin{pmatrix}
        I_m&0\\0&I_n-R
    \end{pmatrix}.
\end{align*}
Consequently, 
\begin{align*}
    \rank(M,G)=\rank M,\quad\hB_0N=(\hB,\hC(I-R)).
\end{align*}
It follows from \autoref{thm:spectral-criteria} (ii) that system \eqref{eq:backward-system} is $L^2$-stabilizable at $t=0$ if and only if 
\begin{align*}
    \rank(\lambda I-\hA,\hB,\hC(I-R))=n,\quad\forall\lambda\in\bar\dbC_+.
\end{align*}
By \cite[Theorem 5.14]{zuo2026}, the equation \eqref{eq:algebraic-Riccati-equation-backward} admits a largest symmetric solution $\bar S$ satisfying 
\begin{align*}
    \bar S\geq0,\quad\im\bar S=\sE_0=\im(I-R).
\end{align*}
Consequently, $\im(\hC\bar S)=\im(\hC(I-R))$.
Thus, the above rank condition is equivalent to \eqref{eq:Hautus-t=0}.
This completes the proof.
\end{proof}

\begin{remark}
    By \cite[Theorem 5.12]{zuo2026}, the range of $\bar S$ can be computed in at most $n$ stages.
    Hence, condition \eqref{eq:Hautus-t=0} can be verified without solving the algebraic Riccati equation \eqref{eq:algebraic-Riccati-equation-backward}.
\end{remark}


\end{document}